\documentclass[11pt,a4paper]{article}
\usepackage[vmargin=2.5cm, hmargin=12.3mm]{geometry}
\usepackage[T1]{fontenc}

\usepackage{amsthm}
\usepackage{amsmath}
\usepackage{amssymb}
\usepackage{mathabx}
\usepackage{quiver}
\usepackage{tikz-cd}
\usepackage{mathtools}
\usepackage{xcolor}
\usepackage{graphicx}

\theoremstyle{definition}
\newtheorem{theo}{Theorem}[section]

\newtheorem{prop}[theo]{Proposition}
\newtheorem{defi}[theo]{Definition}

\newtheorem{pozn}[theo]{Remark}
\newtheorem{con}[theo]{Construction}
\newtheorem{nota}[theo]{Notation}
\newtheorem{pr}[theo]{Example}

\newcommand\mbba{\mathbb{A}}

\newcommand\cb{\mathcal {B}}
\newcommand\cc{\mathcal {C}}
\newcommand\cd{\mathcal {D}}

\newcommand\ck{\mathcal {K}}

\DeclareMathOperator{\cat}{Cat}

\DeclareMathOperator{\ob}{ob}

\newcommand{\LaxAlg}[1]{\mathrm{Lax}\text{-}#1\text{-}\mathrm{Alg}_l}
\newcommand{\ColaxAlg}[1]{\mathrm{Colax}\text{-}#1\text{-}\mathrm{Alg}_l}
\newcommand{\LaxAlgc}[1]{\mathrm{Lax}\text{-}#1\text{-}\mathrm{Alg}_c}
\newcommand{\ColaxAlgc}[1]{\mathrm{Colax}\text{-}#1\text{-}\mathrm{Alg}_c}

\usepackage{bbold}

\newcommand{\hck}{\widehat{\ck}}
\newcommand{\wT}{\widetilde{T}}

\newcommand{\id}{1}
\newcommand{\jed}{\top}
\newcommand{\dva}{\mathtt{2}}
\newcommand{\C}{C}

\newcommand{\x}{\times}
\newcommand{\ox}{\otimes}
\DeclareMathOperator*{\colim}{colim}
\DeclareMathOperator*{\coker}{coker}

\newcommand{\cF}{\mathcal{F}}

\usepackage{hyperref}
\hypersetup{
    bookmarksnumbered=true
}

\begin{document}

\title
{Distributive laws for lax algebras}
\author{Miloslav {\v S}t{\v e}p{\' a}n, Dominik Trnka}

\maketitle

\begin{abstract}
We study 2-distributive laws between 2-monads and the induced distributivity at the level of their lax algebras. We describe the lifting of one of the 2-monads to the 2-category of lax algebras of the other, and characterize lax algebras of this lifting in terms of four equations. These lax algebras induce lax algebras of the composite 2-monad, but, contrary to the pseudo case, this assignment is not an equivalence. We also introduce distributive laws between a colax and a lax algebra. Finally, we give several examples of distributive laws, involving the formal theory of monads and comonads, monoidal monads, lax functors, limits and colimits, monoidal fibrations and bi-actegories.
\end{abstract}

\tableofcontents

\section{Introduction}

The goal of this paper is to develop a theory of distributive laws between lax and colax algebras of 2-monads $T_1, T_2$ on a 2-category~$\ck$ that are equipped with a 2-distributive law $\lambda\colon T_1 T_2 \Rightarrow T_2 T_1$.
Assume that a $T_1$-algebra structure and a $T_2$-algebra structure on an object $A$ are given by morphisms
$$a_1\colon T_1A \to A,\qquad  a_2\colon T_2A \to A.$$ 
A distributive law between $a_1$ and $a_2$ with respect to the 2-distributive law $\lambda$ will be a 2-cell $\xi$ in $\ck$ that satisfies certain equalities.
\[\begin{tikzcd}
	{T_{1}T_{2}A} && {T_1A} \\
	{T_{2}T_{1}A} \\
	{T_2A} && A
	\arrow["{T_1a_2}", from=1-1, to=1-3]
	\arrow["{\lambda_A}"', from=1-1, to=2-1]
	\arrow["\xi", between={0.2}{0.8}, Rightarrow, nfold, from=1-3, to=3-1]
	\arrow["{a_1}", from=1-3, to=3-3]
	\arrow["{T_2a_1}"', from=2-1, to=3-1]
	\arrow["{a_2}"', from=3-1, to=3-3]
\end{tikzcd}\]
Such a 2-cell appears naturally in many contexts where two categorical structures interact, for instance:
\begin{itemize}

\item If $s,t\colon A\to A$ are two monads on a category $A$, a distributive law between them (in the sense of~\cite{distrlaws}) consists of a natural transformation
$$\xi_a\colon st(a)\longrightarrow ts(a)$$
compatible with the multiplications and units of the two monads. In this case, $T_1=T_2=1_{\cat}$ and $\lambda$ is the identity 2-natural transformation. This notion can also be adapted to the setting where $t$ is a monad and $s$ is a comonad \cite{BVS}.

\item If $t\colon A \to A$ is a monad on a category $A$ that also admits a monoidal structure $\ox\colon A\x A \to A$, the two structures may, under suitable conditions, be combined into a \textit{monoidal monad}~\cite{Kock}, where the 2-cell $\xi$ consists of components
\[ \xi_{a,b}\colon  t(a) \ox t(b) \longrightarrow t(a\ox b),\] compatible with the monad and the monoidal structure. Here, $T_1=M$ is the free strict monoidal category 2-monad on the 2-category of categories, and $T_2=1_{\cat}$ is the identity 2-monad.

\item A \textit{monoidal fibration} \cite{Shulman} over a monoidal category $(C,\otimes)$ is a strict monoidal functor $p\colon A\to C$ which is also a fibration, such that the tensor product of $A$ preserves cartesian arrows. Writing $f^*(y)$ for the domain of a chosen cartesian lift of a map $f\colon x\to p(y)$ in $C$, there are canonical comparison maps 
\[\xi\colon f_1^*(y_1)\ox f_2^*(y_2) \xlongrightarrow{\exists!} (f_1\ox f_2)^*(y_1\ox y_2),\]
and the preservation condition says precisely that they are invertible.
\item If a category $A$ carries a left action $\odot$ of a monoidal category $C$ and a right action $\boxdot$ of a monoidal category~$D$, these combine into a bi-actegory~\cite{CG} (or a bimodule category~\cite{bimod} in the linear setting), where the actions are connected by a natural isomorphism
\[\xi_{c,a,d}\colon c\odot(a\boxdot d)\longrightarrow(c\odot a)\boxdot d\]
compatible with both actions.
\item If $A$ is a category which admits $J_1$-colimits and $J_2$-limits, for any diagram $D\colon J_1 \x J_2 \to A$  there is a canonical comparison
\[\xi\colon \colim_{J_1}(\lim_{J_2}D_{j_1})\xrightarrow{\exists!} \lim_{J_2}(\colim_{J_1}D_{j_2}),\]
 induced by the universal properties of colimits and limits. We provide more details on these examples in Section~\ref{SEKCE_prikladv2}.
\end{itemize}

As mentioned in the first example, when restricted to $T_1 = T_2 = 1_{\ck}$ and $\lambda=1_{1_\ck}$, the theory reduces to that of distributive laws between monads internal to a 2-category $\ck$. As such, this paper can be seen as a generalization of the formal theory of monads to the \textit{formal theory of lax algebras} with respect to a 2-distributive law $\lambda\colon T_1 T_2 \Rightarrow T_2 T_1$. The formal theory of monads has a role beyond being an example; it is used as a verification of our definitions (Proposition \ref{PROP_distrlaw_justifikace}), as well as a tool in the proof of one of the main results (Theorem \ref{velkej hajzl}).

The study of monads and their distributive laws internal to a 2-category has a long history, originating in \cite{distrlaws,formalthry}.
A categorification of these results that involves two-dimensional monads and their distributive laws has been studied in \cite{distlawspsmonads}, \cite{psdistlaws}, \cite{distlawspsmonads2}, \cite{formalthrypsmonads}.

The course of this paper differs in two ways. First, we work with strict 2-monads instead of pseudomonads; we chose this level of generality because it allows us to offer complete proofs of all statements, and because for many algebraic structures appearing in 2-category theory, 2-monads suffice.

Second, our focus is on algebras whose associator and unitor need not be invertible. In this generality, we observe phenomena not present in the pseudo case: lax algebras for the composite 2-monad do not correspond to lax algebras of the lifted 2-monad. The theory is meaningful even when one of the algebras is lax and the other colax, in which case the `composite $T_2 T_1$-algebra construction' is not available at all. The present work originated in \cite{MT2}, in which normal lax and colax algebras with the 2-distributive law $\lambda$ invertible were the focus. It was shown there that an abelian category is equivalently an additive category equipped with distributing normal lax and colax structures. We recall this in Example~\ref{PR_abeliancats}.

\bigskip

\noindent Let us summarize the main results:
 \begin{enumerate}
     \item[(1)] Lax algebras and their distributive laws are precisely monads and their distributive laws internal to an appropriate 2-category (Propositions~\ref{PROP_monads_in_para}, \ref{PROP_distrlaw_justifikace}).
\item[(2)] A 2-distributive law $\lambda\colon T_1 T_2 \Rightarrow T_2 T_1$ induces a lifting $\wT_2$ of $T_2$ to lax $T_1$-algebras (Theorem \ref{THM_lifting_of_T2}), and lax $\wT_2$-algebras are precisely pairs of lax $T_i$-algebras equipped with the 2-cell $\xi$ (Theorem \ref{lax distr laws as lax algebras}).
\item[(3)] There is a 2-functor from the 2-category of lax $\wT_2$-algebras to the 2-category of lax $T_2 T_1$-algebras (Theorem \ref{velkej hajzl}) which generalizes the `composite monad' construction from the formal theory of monads.
 \end{enumerate}

\noindent The paper is organized as follows:

\begin{itemize}
\item In Section~\ref{SEKCE_prelims}  we recall the 2-category of monads and the 2-category of distributive laws between monads internal to a 2-category $\ck$. We also recall the 2-category of lax $T$-algebras for a 2-monad $T$, and link lax algebras and monads together using a 2-categorical version of the Para construction associated to an actegory (Construction~\ref{CON_paraconstr}).

\item Section~\ref{SEKCE_distributivelawtalgs} has two parts. In Section~\ref{SEKCE_rewriting_laws} we define a distributive law between a lax $T_1$-algebra and a lax $T_2$-algebra as a 2-cell $\xi$ satisfying two axioms involving the associators and two axioms involving unitors. In Section~\ref{SEKCE_lifting_monads} we state and prove Theorem \ref{THM_lifting_of_T2} and Theorem~\ref{lax distr laws as lax algebras}.

\item Section~\ref{SEKCE_composite2monad} is devoted to Theorem \ref{velkej hajzl}.

\item Section~\ref{SEKCE_mixed_rewriting_laws} introduces mixed distributive laws between colax and lax algebras and derives results analogous to Section~\ref{SEKCE_distributivelawtalgs}.

\item Section \ref{SEKCE_prikladv2} is devoted to examples of naturally occurring distributive laws. We consider monads inside a 2-category (Example~\ref{Katka prijede az zitra odpoledne}), a lax $T$-algebra distributing over a monad, in particular monoidal monads (Example~\ref{PR_T1id_T2lib}), lax functors (Example~\ref{PR_laxfuns}), categories equipped with a zero object (Example~\ref{example:pointed}), commutativity of limits and colimits (Example~\ref{limits and colimits}), monoidal fibrations (Example~\ref{example:monoidal fibrations}), and bi-actegories (also called bimodule categories; Example~\ref{bimoduly}). We also recall the characterization of abelian categories from the neighboring paper~\cite{MT2} (Example~\ref{PR_abeliancats}), and an example of rig categories (Example~\ref{PR_rigcats}), which lies slightly outside our framework.
\end{itemize}

\subsection*{Notation}

To lighten the notation, we sometimes omit the subscripts indicating components of 2-natural transformations when there is no risk of confusion. At places, we use $x\cdot \alpha$ and $\alpha \cdot x$  to denote left and right whiskerings. Otherwise whiskering is performed plainly by juxtaposition. Small Greek letters stand typically for 2-cells, whereas 1-cells are denoted by small Latin letters.

\subsection*{LLM Disclosure}
Construction~\ref{CON_paraconstr}, which gives a complete and short proof of Theorem~\ref{velkej hajzl}, and some of the examples of distributive laws in Section~\ref{SEKCE_prikladv2} emerged from discussions with a large language model. A model was also used to suggest improvements to the wording, style and typography of the text. All other work has been produced by the authors, and all LLM-produced content has been carefully  verified by the authors.

\section{2-monads, lax algebras, and the Para construction}\label{SEKCE_prelims}

\subsection{Monads in a 2-category}

The results and definitions in this section come mainly from \cite{formalthry}.
\begin{defi}
Let $\ck$ be a 2-category. A \textit{monad} $\mbba := (A,t, \mu, \eta)$ in $\ck$ consists of an object $A$, a 1-cell $t\colon A \to A$, and 2-cells $\mu\colon t^2 \Rightarrow t$, $\eta\colon 1_A \Rightarrow t$ that satisfy the following associativity and unit laws:
\begin{subequations}
\begin{align}
    \mu \circ t \mu &= \mu \circ \mu t,\label{monad_assoc}\\
    \mu \circ t \eta &= 1_t,\label{monad_unit1}\\
    \mu \circ \eta t &= 1_t.\label{monad_unit2}
\end{align}
\end{subequations}

\noindent Given two monads $\mbba' = (A',t',\mu',\eta')$ and $ \mbba'' = (A'',t'',\mu'',\eta'')$, a \textit{lax morphism}
\[ (f,\phi)\colon \mbba' \to \mbba'',\] consists of a 1-cell $f\colon A'\to A''$ and a 2-cell:
\[\begin{tikzcd}
	{A'} && {A''} \\
	{A'} && {A''}
	\arrow[""{name=0, anchor=center, inner sep=0}, "f", from=1-1, to=1-3]
	\arrow["{t'}"', from=1-1, to=2-1]
	\arrow["{t''}", from=1-3, to=2-3]
	\arrow[""{name=1, anchor=center, inner sep=0}, "f"', from=2-1, to=2-3]
	\arrow["{\phi}", between={0.2}{0.8}, Rightarrow, nfold, from=0, to=1]
\end{tikzcd}\]
satisfying the \textit{associativity} and \textit{unit laws}:
\begin{subequations}
\begin{align}
    f\mu'\circ\phi t'\circ t''\phi
        &=\phi\circ\mu''f,\label{monadlaxmorassoc}\\
    \phi\circ\eta''f
        &=f\eta'\label{monadlaxmorunit}.
\end{align}
\end{subequations}
Recall that there is also a notion of a \textit{colax} morphism of monads, in which the direction of the 2-cell $\phi$ is reversed.

A \textit{monad 2-cell} $\alpha\colon (f,\phi)\Rightarrow(g,\psi)$ between lax morphisms of monads is a 2-cell $\alpha\colon f\Rightarrow g$ in $\ck$ satisfying:
\begin{equation}\label{monadtwocell}
    \alpha t'\circ\phi =\psi\circ t''\alpha.
\end{equation}
Together, monads, lax morphisms and monad 2-cells form a 2-category that we denote by $\mathrm{Mnd}(\ck)$.

\end{defi}

\begin{defi}\label{Katka_jeste_spi}
Let $\mbba_1 := (A, t_1, \mu_1, \eta_1)$, $\mbba_2 := (A, t_2, \mu_2, \eta_2)$ be monads which share the same object~$A$. A~2-cell $\lambda\colon t_1 \circ t_2 \Rightarrow t_2 \circ t_1$ will be called a \textit{distributive law} of $t_1$ over $t_2$ if:
\begin{itemize}
    \item $(t_1, \lambda)\colon \mbba_2 \to \mbba_2$ is a colax morphism of monads,
    \item $(t_2, \lambda)\colon \mbba_1 \to \mbba_1$ is a lax morphism of monads.
\end{itemize}
This amounts to the usual conditions~\cite[p.~120]{distrlaws}:
\begin{subequations}
\begin{align}
\lambda \circ \eta_1 t_2 &= t_2 \eta_1,\label{EQ_distrlawunit1}\\
\lambda \circ t_1 \eta_2 &= \eta_2 t_1,\label{EQ_distrlawunit2}\\
t_2 \mu_1 \circ \lambda t_1 \circ t_1 \lambda &= \lambda \circ \mu_1 t_2,\label{EQ_distrlawassoc1}\\
\lambda \circ t_1 \mu_2 &= \mu_2 t_1 \circ t_2 \lambda \circ \lambda t_2.\label{EQ_distrlawassoc2}
\end{align}
\end{subequations}
We denote the distributive law as a triple $(\mbba_1,\lambda,\mbba_2)$.

Let $(\mbba_1', \lambda', \mbba_2')$, $(\mbba_1'', \lambda'', \mbba_2'')$ be two pairs of monads with distributive laws between them. In particular the underlying object of $\mbba_1'$ and $\mbba_2'$ is $A'$, and the underlying object of $\mbba_1''$ and $\mbba_2''$ is $A''$. A \textit{morphism of distributive laws}
\[ (f, \phi_1, \phi_2)\colon (\mbba_1', \lambda', \mbba_2') \to (\mbba_1'', \lambda'', \mbba_2'')\]
is a 1-cell $f\colon A'\to A''$ and two 2-cells
\[\begin{tikzcd}
	{A'} && {A''} & {A'} && {A''} \\
	{A'} && {A''} & {A'} && {A''}
	\arrow[""{name=0, anchor=center, inner sep=0}, "f", from=1-1, to=1-3]
	\arrow["{t_1'}"', from=1-1, to=2-1]
	\arrow["{t_1''}", from=1-3, to=2-3]
	\arrow[""{name=1, anchor=center, inner sep=0}, "f", from=1-4, to=1-6]
	\arrow["{t_2'}"', from=1-4, to=2-4]
	\arrow["{t_2''}", from=1-6, to=2-6]
	\arrow[""{name=2, anchor=center, inner sep=0}, "f"', from=2-1, to=2-3]
	\arrow[""{name=3, anchor=center, inner sep=0}, "f"', from=2-4, to=2-6]
	\arrow["{\phi_1}", between={0.2}{0.8}, Rightarrow, nfold, from=0, to=2]
	\arrow["{\phi_2}", between={0.2}{0.8}, Rightarrow, nfold, from=1, to=3]
\end{tikzcd}\]
for which $(f, \phi_i)\colon \mbba'_i \to \mbba''_i$ is a lax morphism of monads for $i \in \{ 1,2 \}$, and also the following compatibility condition is satisfied:
\begin{equation}\label{distrlawmor}
\begin{tikzcd}[row sep={3em,between origins},
  column sep={3em,between origins}]
	{A'} && {A''} && {A''} \\
	\\
	{A'} && {A''} && {A''} \\
	&& {A'}
	\arrow["f", from=1-1, to=1-3]
	\arrow["{t_1'}"', from=1-1, to=3-1]
	\arrow["{t_2''}", from=1-3, to=1-5]
	\arrow["{\phi_1}", between={0.2}{0.8}, Rightarrow, nfold, from=1-3, to=3-1]
	\arrow["{t_1''}", from=1-3, to=3-3]
	\arrow["{\lambda''}", between={0.2}{0.8}, Rightarrow, nfold, from=1-5, to=3-3]
	\arrow["{t_1''}", from=1-5, to=3-5]
	\arrow["f", from=3-1, to=3-3]
	\arrow["{t_2'}"', from=3-1, to=4-3]
	\arrow["{t_2''}", from=3-3, to=3-5]
	\arrow["{\phi_2}", Rightarrow, nfold, from=3-3, to=4-3]
	\arrow["f"', from=4-3, to=3-5]
\end{tikzcd}
\ = \
\begin{tikzcd}[row sep={3em,between origins},
  column sep={3em,between origins}]
	{A'} && {A''} && {A''} \\
	&& {A'} \\
	{A'} &&&& {A''} \\
	&& {A'}
	\arrow["f", from=1-1, to=1-3]
	\arrow["{t'_2}"', from=1-1, to=2-3]
	\arrow["{t'_1}"', from=1-1, to=3-1]
	\arrow["{t''_2}", from=1-3, to=1-5]
	\arrow["{\phi_2}", Rightarrow, nfold, from=1-3, to=2-3]
	\arrow["{t_1''}", from=1-5, to=3-5]
	\arrow["{\phi_1}", between={0.2}{0.8}, Rightarrow, nfold, from=1-5, to=4-3]
	\arrow["f"', from=2-3, to=1-5]
	\arrow["{\lambda'}", between={0.2}{0.8}, Rightarrow, nfold, from=2-3, to=3-1]
	\arrow["{t_1'}", from=2-3, to=4-3]
	\arrow["{t_2'}"', from=3-1, to=4-3]
	\arrow["f"', from=4-3, to=3-5]
\end{tikzcd}
\end{equation}

\noindent A \textit{2-cell} between two morphisms
\[\begin{tikzcd}
	{(\mbba_1', \lambda', \mbba_2')} && {(\mbba_1'', \lambda'', \mbba_2'')}
	\arrow[""{name=0, anchor=center, inner sep=0}, "{(f, \phi_1,\phi_2)}", curve={height=-18pt}, from=1-1, to=1-3]
	\arrow[""{name=1, anchor=center, inner sep=0}, "{(g,\psi_1,\psi_2)}"', curve={height=18pt}, from=1-1, to=1-3]
	\arrow["\alpha", between={0.2}{0.8}, Rightarrow, nfold, from=0, to=1]
\end{tikzcd}\]
is a 2-cell in $\ck$ that is a monad 2-cell $\alpha\colon (f, \phi_i) \Rightarrow (g, \psi_i)$, for both $i \in \{1,2 \}$.
\end{defi}

\begin{nota}\label{distK}
Distributive laws, morphisms between distributive laws, and their 2-cells form a 2-category that we will denote by $\mathrm{Dist}(\ck)$.
\end{nota}

\begin{theo}\label{PROP_composite_monad}
    The 2-category $\mathrm{Dist}(\ck)$ of distributive laws is isomorphic to the 2-category $\mathrm{Mnd}(\mathrm{Mnd}(\ck))$.
    Moreover, there is a 2-functor
    \[ \mathrm{Mnd}(\mathrm{Mnd}(\ck)) \to \mathrm{Mnd}(\ck)\]
defined as follows:
\begin{itemize}
    \item It sends a distributive law $(\mbba_1,\lambda,\mbba_2)$ to the monad $\mbba := (A, t_2 \circ t_1, \mu,\eta)$, with the 2-cells $\mu, \eta$ being:
\[
\mu :=
\begin{tikzcd}
	A & A & A & A & A \\
	& {} & A & {}
	\arrow["{t_1}", from=1-1, to=1-2]
	\arrow["{t_1}"', curve={height=12pt}, from=1-1, to=2-3]
	\arrow["{t_2}", from=1-2, to=1-3]
	\arrow["{\mu_1}"'pos=0.35, between={0}{0.7}, Rightarrow, nfold, from=1-2, to=2-2]
	\arrow["{t_1}"{description}, from=1-2, to=2-3]
	\arrow["{t_1}", from=1-3, to=1-4]
	\arrow["\lambda", Rightarrow, nfold, from=1-3, to=2-3]
	\arrow["{t_2}", from=1-4, to=1-5]
	\arrow["{\mu_2}"pos=0.35, between={0}{0.7}, Rightarrow, nfold, from=1-4, to=2-4]
	\arrow["{t_2}"{description}, from=2-3, to=1-4]
	\arrow["{t_2}"', curve={height=12pt}, from=2-3, to=1-5]
\end{tikzcd}
,
\qquad 
\eta :=
\begin{tikzcd}
	A & A & A
	\arrow[""{name=0, anchor=center, inner sep=0}, "{1_A}", curve={height=-12pt}, from=1-1, to=1-2]
	\arrow[""{name=1, anchor=center, inner sep=0}, "{t_1}"', curve={height=12pt}, from=1-1, to=1-2]
	\arrow[""{name=2, anchor=center, inner sep=0}, "{1_A}", curve={height=-12pt}, from=1-2, to=1-3]
	\arrow[""{name=3, anchor=center, inner sep=0}, "{t_2}"', curve={height=12pt}, from=1-2, to=1-3]
	\arrow["{\eta_1}", between={0.2}{0.8}, Rightarrow, nfold, from=0, to=1]
	\arrow["{\eta_2}", between={0.2}{0.8}, Rightarrow, nfold, from=2, to=3]
\end{tikzcd}.\]
\item It sends a morphism $(f,\phi_1,\phi_2)$ to the morphism $(f,\phi)\colon \mbba' \to \mbba''$, where the 2-cell $\phi$ is given~by:
\[\begin{tikzcd}
	{A'} && {A''} \\
	{A'} && {A''} \\
	{A'} && {A'' .}
	\arrow[""{name=0, anchor=center, inner sep=0}, "f", from=1-1, to=1-3]
	\arrow["{t'_1}"', from=1-1, to=2-1]
	\arrow["{t_1''}", from=1-3, to=2-3]
	\arrow[""{name=1, anchor=center, inner sep=0}, "f"{description}, from=2-1, to=2-3]
	\arrow["{t'_2}"', from=2-1, to=3-1]
	\arrow["{t_2''}", from=2-3, to=3-3]
	\arrow[""{name=2, anchor=center, inner sep=0}, "f"', from=3-1, to=3-3]
	\arrow["{\phi_1}", between={0.2}{0.8}, Rightarrow, nfold, from=0, to=1]
	\arrow["{\phi_2}", between={0.2}{0.8}, Rightarrow, nfold, from=1, to=2]
\end{tikzcd}\]
\item It sends a 2-cell $\alpha$ to $\alpha$.
\end{itemize}
\end{theo}
\begin{proof}
This result has been known since \cite{formalthry} and the proof is straightforward. Regarding the first part of the claim, details have been given in \cite[3.2--3.4]{iterdistrlaws}. The proof of the second part has been given more generally in \cite[Theorem 4.10]{twodimbifunctorthm}, which concerns lax functors $\cb \times \cc \to \ck$. It specializes to monads and their distributive laws when $\cb = \cc = *$, the terminal 2-category.
\end{proof}

\begin{nota}
    In case $\ck := 2\text{-}\mathrm{CAT}$ is the 2-category of (locally small) 2-categories, the monads therein will be called \textit{2-monads} and denoted by $(T,m,i)$, or $T$ for short. A distributive law therein will be called a \textit{2-distributive~law} and denoted by $\lambda$.
\end{nota}

\subsection{Lax algebras and the Para construction}
We recall the standard definitions of a lax algebra and a lax morphism. Then we introduce a 2-categorical variant of the Para construction of \cite[Def.~2]{parapara} and we link lax algebras in $\ck$ to monads in the Para construction $\hck$.

\begin{defi}\label{definition:lax algebra}
Let $(T,m,i)$ be a 2-monad on a 2-category $\ck$. A lax $T$-algebra $\mbba
:= (A,a,\gamma,\iota)$ consists of an object $A$, a 1-cell $a\colon TA \to A$ and two 2-cells
\[\begin{tikzcd}
	{T^2A} & {} & TA \\
	TA & {} & A
	\arrow["Ta", from=1-1, to=1-3]
	\arrow["{m_A}"', from=1-1, to=2-1]
	\arrow["\gamma", between={0.2}{0.8}, Rightarrow, nfold, from=1-2, to=2-2]
	\arrow["a", from=1-3, to=2-3]
	\arrow["a"', from=2-1, to=2-3]
\end{tikzcd}
\qquad
\begin{tikzcd}
	A & \\
	TA & A
	\arrow["{i_A}"', from=1-1, to=2-1]
	\arrow[""{name=0, anchor=center, inner sep=0}, "1", from=1-1, to=2-2]
	\arrow["a"', from=2-1, to=2-2]
	\arrow["\iota"', between={0.2}{1}, Rightarrow, nfold, from=0, to=2-1]
\end{tikzcd}\]
called the \textit{associator} and the \textit{unitor} that satisfy associativity and unit laws:
\begin{subequations}
\begin{align}
\gamma Tm_A \circ a T \gamma &= \gamma m_{TA} \circ \gamma T^2 a,   \label{Dnes jsem objevil moc hezkou sushi restauraci}\\
\gamma Ti_A \circ a T\iota &= 1_a,  \label{Je to necely kilometr z kanclu.}\\
\gamma i_{TA} \circ \iota a &= 1_a. \label{Priste si tam dam ramen.}
\end{align}
\end{subequations}
A \textit{lax morphism} between lax $T$-algebras $(f,\phi)\colon (A',a',\gamma',\iota') \to (A'',a'',\gamma'',\iota'')$ is a pair of a 1-cell $f\colon A'\to A''$ and a 2-cell:
\[\begin{tikzcd}
	{TA'} && {TA''} \\
	{A'} && {A''}
	\arrow[""{name=0, anchor=center, inner sep=0}, "Tf", from=1-1, to=1-3]
	\arrow["{a'}"', from=1-1, to=2-1]
	\arrow["{a''}", from=1-3, to=2-3]
	\arrow[""{name=1, anchor=center, inner sep=0}, "f"', from=2-1, to=2-3]
	\arrow["{\phi}", between={0.2}{0.8}, Rightarrow, nfold, from=0, to=1]
\end{tikzcd}\]
satisfying the associativity and unit laws:
\begin{subequations}
\begin{align}
f \gamma ' \circ \phi Ta' \circ a'' T\phi &= \phi m_{A'} \circ \gamma'' T^2 f,\label{laxmor_assoc}\\
\phi i_{A'} \circ \iota''f &= f \iota'. \label{laxmor_unit}
\end{align}
\end{subequations}
An \textit{algebra 2-cell} $\alpha\colon (f,\phi) \Rightarrow (g,\psi)\colon (A',a',\gamma',\iota') \to (A'',a'',\gamma'',\iota'')$ is a 2-cell $\alpha\colon f \Rightarrow g$ satisfying:
\begin{equation}
\psi \circ a'' T\alpha = \alpha a' \circ \phi\label{alg_2cell}.
\end{equation}
\end{defi}

\begin{nota}
    We denote by $\LaxAlg{T}$ the 2-category of lax $T$-algebras, lax $T$-algebra morphisms and algebra 2-cells. Reversing the 2-cell $\phi$ in the definition of a lax morphism leads to colax morphisms of lax algebras, and the resulting 2-category is denoted by $\LaxAlgc{T}$. Reversing the 2-cells $\gamma, \iota$ in Definition~\ref{definition:lax algebra}, we arrive at \textit{colax algebras}, and their 2-categories are denoted by $\ColaxAlg{T}$ and $\ColaxAlgc{T}$, depending on the choice of lax or colax morphisms.
\end{nota}

The following is a 2-categorical variant of the \textit{Para construction} associated to a category $\cc$ equipped with the canonical $[\cc, \cc]$-actegory structure, see \cite[Def.~2]{parapara}. The difference is that we work with a 2-category, and commutative triangles are replaced by lax triangles.

\begin{con}\label{CON_paraconstr}
    Let $\ck$ be a 2-category. Define a new 2-category $\hck$ as follows.

    \begin{itemize}
        \item The objects of $\hck$ are the same as objects of $\ck$.
        \item A 1-cell $A \to B$ is a pair $(F\colon \ck \to \ck, f\colon FA \to B)$ of a 2-functor and a 1-cell in~$\ck$. The composite of 1-cells $(F,f)$ and $(G, g\colon GB \to C)$ is $(GF, g \circ Gf)$.
        \item A 2-cell $(\alpha, \sigma)\colon (F',f') \Rightarrow (F'',f'')\colon A \to B$ is a pair of a 2-natural transformation $\alpha\colon F'\Rightarrow F''$ and a 2-cell $\sigma\colon f' \Rightarrow f'' \alpha_A$ in $\ck$, as in
     \[
\begin{tikzcd}[row sep=scriptsize, column sep=scriptsize]
	{F'A} & {} & \\
	&& B \ .\\
	{F''A} & {}
	\arrow["{f'}", curve={height=-12pt}, from=1-1, to=2-3]
	\arrow["{\alpha_A}"', from=1-1, to=3-1]
	\arrow["\sigma"', shift right=4, between={0.2}{0.7}, Rightarrow, nfold, from=1-2, to=3-2]
	\arrow["{f''}"', curve={height=12pt}, from=3-1, to=2-3]
\end{tikzcd}\]
        The vertical composition of 2-cells $(\alpha, \sigma)$ and $(\alpha', \sigma')\colon (F'',f'') \Rightarrow (F''',f''')$ is given by $(\alpha' \circ \alpha, \sigma' \alpha_A \circ \sigma)$.
        \item The identity 1-cell on $A$ is $(1_{\ck}, 1_A)$, and the identity 2-cell on a 1-cell $(F,f)$ is $(1_F, 1_f)$.
        \item The whiskerings of $(\alpha,\sigma)$ by $(G,g)$ and of $(\beta,\tau)$ by $(F,f)$ displayed below are the 2-cells $(G\alpha, g\, G\sigma)$ and $(\beta F, \tau\, G' f)$, respectively.
\[\begin{tikzcd}
	A && B && C
	\arrow[""{name=0, anchor=center, inner sep=0}, "{(F',f')}", curve={height=-18pt}, from=1-1, to=1-3]
	\arrow[""{name=1, anchor=center, inner sep=0}, "{(F'',f'')}"', curve={height=18pt}, from=1-1, to=1-3]
	\arrow["{(G,g)}", from=1-3, to=1-5]
	\arrow["{(\alpha,\sigma)}", between={0.2}{0.8}, Rightarrow, nfold, from=0, to=1]
\end{tikzcd}
\qquad
\begin{tikzcd}
	A && B && C
	\arrow["{(F,f)}", from=1-1, to=1-3]
	\arrow[""{name=0, anchor=center, inner sep=0}, "{(G',g')}", curve={height=-18pt}, from=1-3, to=1-5]
	\arrow[""{name=1, anchor=center, inner sep=0}, "{(G'',g'')}"', curve={height=18pt}, from=1-3, to=1-5]
	\arrow["{(\beta,\tau)}", between={0.2}{0.8}, Rightarrow, nfold, from=0, to=1]
\end{tikzcd}\]
\end{itemize}
\end{con}

\begin{prop}\label{PROP_monads_in_para}
    The following holds in the 2-category $\hck$.
    \begin{itemize}
        \item Pairs $(T, \mbba)$ of a 2-monad $(T,m,i)$ and a lax $T$-algebra $\mbba$ correspond precisely to monads in $\hck$.
        \item A lax $T$-algebra morphism $(f, \phi)\colon \mbba' \to \mbba''$ corresponds precisely to a lax morphism of monads $(T, \mbba')\to (T, \mbba'')$, whose 1-cell component is the pair $(1_\ck, f\colon A' \to A'')$, and whose 2-cell component is the pair $(1_T, \phi).$ That is, the left 2-cell in $\ck$ translates as the right 2-cell in $\hck$.
\[
\begin{tikzcd}
	{TA'} && {TA''} \\
	{A'} && {A''}
	\arrow[""{name=0, anchor=center, inner sep=0}, "Tf", from=1-1, to=1-3]
	\arrow[""{name=0p, anchor=center, inner sep=0}, phantom, from=1-1, to=1-3, start anchor=center, end anchor=center]
	\arrow["{a'}"', from=1-1, to=2-1]
	\arrow["{a''}", from=1-3, to=2-3]
	\arrow[""{name=1, anchor=center, inner sep=0}, "f"', from=2-1, to=2-3]
	\arrow[""{name=1p, anchor=center, inner sep=0}, phantom, from=2-1, to=2-3, start anchor=center, end anchor=center]
	\arrow["\phi", between={0.2}{0.8}, Rightarrow, nfold, from=0p, to=1p]
\end{tikzcd} \qquad
\begin{tikzcd}
	{A'} && {A''} \\
	{A'} && {A''}
	\arrow[""{name=0, anchor=center, inner sep=0}, "{(1_\ck, f)}", from=1-1, to=1-3]
	\arrow[""{name=0p, anchor=center, inner sep=0}, phantom, from=1-1, to=1-3, start anchor=center, end anchor=center]
	\arrow["{(T,a')}"', from=1-1, to=2-1]
	\arrow["{(T,a'')}", from=1-3, to=2-3]
	\arrow[""{name=1, anchor=center, inner sep=0}, "{(1_\ck, f)}"', from=2-1, to=2-3]
	\arrow[""{name=1p, anchor=center, inner sep=0}, phantom, from=2-1, to=2-3, start anchor=center, end anchor=center]
	\arrow["{(1_T, \phi)}", between={0.2}{0.8}, Rightarrow, nfold, from=0p, to=1p]
\end{tikzcd}
\]
        \item An algebra 2-cell $\alpha\colon (f, \phi) \Rightarrow (g, \psi)$ corresponds precisely to a monad 2-cell of the form:
\[\begin{tikzcd}
	{(T,\mbba')} &&& {(T,\mbba'')\ .}
	\arrow[""{name=0, anchor=center, inner sep=0}, "{\big((1_\ck, g), (1_T, \psi)\big)}"', curve={height=18pt}, from=1-1, to=1-4]
	\arrow[""{name=1, anchor=center, inner sep=0}, "{\big((1_\ck, f), (1_T, \phi)\big)}", curve={height=-18pt}, from=1-1, to=1-4]
	\arrow["{(1_{1_\ck},\alpha)}", between={0.2}{0.8}, Rightarrow, nfold, from=1, to=0]
\end{tikzcd}\]
    \end{itemize}
\end{prop}
\begin{proof}

We proceed as follows:

\begin{itemize}

\item The data of a monad amounts to an object $A$, an endomorphism $(T, a)$ on it, and 2-cells $$(m, \gamma)\colon (T,a) \circ (T,a) \Rightarrow (T,a) \qquad \text{and} \qquad (i, \iota)\colon (1_{\ck}, 1_A) \Rightarrow (T,a).$$ This corresponds precisely to the data of a 2-functor $T\colon \ck \to \ck$, 2-natural transformations $m\colon T^2 \Rightarrow T$, $i\colon 1_\ck \Rightarrow T$, a 1-cell $a\colon TA \to A$ and 2-cells $\gamma\colon a Ta \Rightarrow a m_A$, $\iota\colon 1_A \Rightarrow ai_A$. 

  Writing out the definitions, the monad associativity axiom
    \[ (m,\gamma) \circ \big((m,\gamma)\cdot(T,a)\big) = (m,\gamma) \circ \big((T,a)\cdot(m,\gamma)\big) \]
    corresponds precisely to the 2-monad associativity axiom~\eqref{monad_assoc}, and the lax $T$-algebra associativity axiom~\eqref{Dnes jsem objevil moc hezkou sushi restauraci}. Next, the monad unit axioms:
    \[ (m,\gamma) \circ \big((T,a)\cdot (i,\iota)\big) = 1_{(T,a)}, \quad (m,\gamma) \circ \big((i,\iota)\cdot (T,a)\big) = 1_{(T,a)} \]
    correspond precisely to the 2-monad unit axioms \eqref{monad_unit1}, \eqref{monad_unit2} and the lax $T$-algebra unit axioms \eqref{Je to necely kilometr z kanclu.}, \eqref{Priste si tam dam ramen.}.

\item The lax monad morphism associativity axiom \eqref{monadlaxmorassoc}:
\begin{align*}
    \big((1_\ck, f)\cdot(m,\gamma')\big) \circ \big((1_T, \phi)\cdot(T,a')\big) \circ \big((T, a'')\cdot(1_T, \phi)\big) &= (1_T, \phi) \circ \big((m,\gamma'')\cdot(1_\ck,f)\big)\\
    (m,f\gamma') \circ (1_{T^2},\phi Ta') \circ (1_{T^2},a'' T\phi) &= (1_T,\phi) \circ (m, \gamma'' T^2f)
\end{align*}
gives exactly the lax algebra morphism associativity axiom \eqref{laxmor_assoc}. Likewise, the lax morphism unit axiom \eqref{monadlaxmorunit} gives the lax algebra morphism unit axiom \eqref{laxmor_unit}:
\begin{align*}
    (1_T, \phi) \circ \big((i, \iota'')\cdot(1_\ck, f)\big) &= \big((1_\ck, f)\cdot (i,\iota')\big)\\
    (1_T, \phi) \circ (i, \iota'' f) &= (i, f \iota')\ .
\end{align*}

\item Finally, the 2-cell axiom \eqref{monadtwocell} is easily seen to correspond to \eqref{alg_2cell}:
\begin{align*}
 \big((1_{1_\ck},\alpha)\cdot(T,a')\big) \circ (1_T, \phi) &= (1_T, \psi) \circ \big((T,a'')\cdot(1_{1_\ck},\alpha)\big)
 \\
 \hspace{8pt} (1_T, \alpha a') \circ (1_T, \phi) &= (1_T, \psi) \circ (1_T,a'' T\alpha)\ . \tag*{\qedhere}
\end{align*}
\end{itemize}

\end{proof}

\section{Distributive laws of lax algebras}\label{SEKCE_distributivelawtalgs}

Throughout the rest of the paper, let $(T_1, m_1, i_1)$ and $(T_2, m_2, i_2)$ be two 2-monads on a 2-category $\ck$, and let $\lambda\colon T_1 T_2 \Rightarrow T_2 T_1$ be a 2-distributive law. In more complicated diagrams we use $T_{jk}$ as a shorthand for the composite $T_j \circ T_k$, and similarly $T_{jkl}$ for $T_j \circ T_k \circ T_l$.

\subsection{Explicit definition of distributive laws}\label{SEKCE_rewriting_laws}

\begin{defi}\label{DEFI_rewriting_law}
Let $\mbba_j:=(A, a_j, \gamma_j, \iota_j)$ be lax $T_j$-algebras, $j \in \{ 1,2 \}$, and $\xi$ a 2-cell as~in
\begin{equation}\label{2-cell xi}
\begin{tikzcd}
	{T_1 T_2 A} && {T_1A} \\
	{T_2 T_1A} \\
	{T_2A} && A .
	\arrow["{T_1a_2}", from=1-1, to=1-3]
	\arrow["{\lambda_A}"', from=1-1, to=2-1]
	\arrow["\xi", between={0.2}{0.8}, Rightarrow, nfold, from=1-3, to=3-1]
	\arrow["{a_1}", from=1-3, to=3-3]
	\arrow["{T_2a_1}"', from=2-1, to=3-1]
	\arrow["{a_2}"', from=3-1, to=3-3]
\end{tikzcd}
\end{equation}
We say that $\xi$ is a \textit{distributive law} of a lax $T_1$-algebra $\mbba_1$ over a lax $T_2$-algebra $\mbba_2$ if it satisfies the following four 2-cell equalities~\eqref{EQ_rewriting}. 
\begin{subequations}
    \label{EQ_rewriting}
\begin{equation}\label{EQ_rewritinglaw_assoc1}
\begin{tikzcd}[row sep={4.5em,between origins},
  column sep={5em,between origins}]
	& {T_{11}A} && {T_1A} \\
	{T_{112}A} & {T_{121}A} & {T_{12}A} \\
	& {T_{211}A} & {T_{21}A} & A \\
	{T_{12}A} & {T_{21}A} & {T_2A}
	\arrow["{T_1a_1}", from=1-2, to=1-4]
	\arrow["{T_1 \xi}", between={0.2}{1}, Rightarrow, nfold, from=1-2, to=2-3]
	\arrow["{a_1}", from=1-4, to=3-4]
	\arrow["\xi", between={0.2}{0.8}, Rightarrow, nfold, from=1-4, to=4-3]
	\arrow["{T_{11}a_2}", from=2-1, to=1-2]
	\arrow[""{name=0, anchor=center, inner sep=0}, "{T_1 \lambda}"', from=2-1, to=2-2]
	\arrow["{m_1{T_2}}"', from=2-1, to=4-1]
	\arrow["{T_{12}a_1}"', from=2-2, to=2-3]
	\arrow["{\lambda{T_1}}"', from=2-2, to=3-2]
	\arrow["{T_1a_2}", from=2-3, to=1-4]
	\arrow["\lambda", from=2-3, to=3-3]
	\arrow["{T_{21}a_1}", from=3-2, to=3-3]
	\arrow["{T_2m_1}"', from=3-2, to=4-2]
	\arrow["{T_2\gamma_1}"', between={0.1}{0.9}, Rightarrow, nfold, from=3-3, to=4-2]
	\arrow["{T_2a_1}", from=3-3, to=4-3]
	\arrow[""{name=1, anchor=center, inner sep=0}, "\lambda"', from=4-1, to=4-2]
	\arrow["{T_2a_1}"', from=4-2, to=4-3]
	\arrow["{a_2}"', from=4-3, to=3-4]
	\arrow["{\eqref{EQ_distrlawassoc1}}"{description}, draw=none, from=0, to=1]
\end{tikzcd}
=
\begin{tikzcd}[row sep={4.5em,between origins},
  column sep={5em,between origins}]
	& {T_{11}A} && {T_1A} \\
	{T_{112}A} \\
	& {T_1A} && A \\
	{T_{12}A} & {T_{21}A} & {T_2A}
	\arrow["{T_1a_1}", from=1-2, to=1-4]
	\arrow["{m_1}", from=1-2, to=3-2]
	\arrow["{\gamma_1}"', between={0.2}{0.8}, Rightarrow, nfold, from=1-4, to=3-2]
	\arrow["{a_1}", from=1-4, to=3-4]
	\arrow["{T_{11}a_2}", from=2-1, to=1-2]
	\arrow["{m_1{T_2}}"', from=2-1, to=4-1]
	\arrow["{a_1}", from=3-2, to=3-4]
	\arrow["\xi"', between={0.1}{0.9}, Rightarrow, nfold, from=3-2, to=4-3]
	\arrow["{T_1a_2}", from=4-1, to=3-2]
	\arrow["\lambda"', from=4-1, to=4-2]
	\arrow["{T_2a_1}"', from=4-2, to=4-3]
	\arrow["{a_2}"', from=4-3, to=3-4]
\end{tikzcd}
\end{equation}

\begin{equation}\label{EQ_rewritinglaw_assoc2}
\begin{tikzcd}
	&& {T_{12}A} && {T_1A} \\
	{T_{122}A} && {T_{12}A} \\
	{T_{212}A} \\
	{T_{221}A} && {T_{21}A} && A \\
	{T_{22}A} && {T_2A}
	\arrow["{T_1a_2}", from=1-3, to=1-5]
	\arrow["{T_1 \gamma_2}", Rightarrow, nfold, from=1-3, to=2-3]
	\arrow["{a_1}", from=1-5, to=4-5]
	\arrow["\xi", between={0.3}{0.7}, Rightarrow, nfold, from=1-5, to=5-3]
	\arrow["{T_{12}a_2}", from=2-1, to=1-3]
	\arrow[""{name=0, anchor=center, inner sep=0}, "{T_1 m_2}"', from=2-1, to=2-3]
	\arrow["{\lambda{T_2}}"', from=2-1, to=3-1]
	\arrow["{T_1 a_2}"', from=2-3, to=1-5]
	\arrow["\lambda", from=2-3, to=4-3]
	\arrow["{T_2\lambda}"', from=3-1, to=4-1]
	\arrow[""{name=1, anchor=center, inner sep=0}, "{m_2 T_1}"', from=4-1, to=4-3]
	\arrow["{T_{22}a_1}"', from=4-1, to=5-1]
	\arrow["{T_2 a_1}"', from=4-3, to=5-3]
	\arrow["{m_2}"', from=5-1, to=5-3]
	\arrow["{a_2}"', from=5-3, to=4-5]
	\arrow["{\eqref{EQ_distrlawassoc2}}"{description}, draw=none, from=0, to=1]
\end{tikzcd}
= 
\begin{tikzcd}
	&& {T_{12}A} && {T_1A} \\
	{T_{122}A} && {T_{21}A} \\
	{T_{212}A} \\
	{T_{221}A} && {T_2A} && A \\
	{T_{22}A} && {T_2A}
	\arrow["{T_1a_2}", from=1-3, to=1-5]
	\arrow["\lambda"', from=1-3, to=2-3]
	\arrow["\xi", between={0.2}{0.8}, Rightarrow, nfold, from=1-5, to=4-3]
	\arrow["{a_1}"', from=1-5, to=4-5]
	\arrow["{T_{12}a_2}", from=2-1, to=1-3]
	\arrow["{\lambda{T_2}}"', from=2-1, to=3-1]
	\arrow["{T_2a_1}"{description}, from=2-3, to=4-3]
	\arrow["{T_2 \xi}", between={0.2}{0.8}, Rightarrow, nfold, from=2-3, to=5-1]
	\arrow["{T_{21}a_2}"{description}, from=3-1, to=2-3]
	\arrow["{T_2\lambda}"', from=3-1, to=4-1]
	\arrow["{T_{22}a_1}"', from=4-1, to=5-1]
	\arrow["{a_2}", from=4-3, to=4-5]
	\arrow["{\gamma_2}", Rightarrow, nfold, from=4-3, to=5-3]
	\arrow["{T_2a_2}"{description}, from=5-1, to=4-3]
	\arrow["{m_2}"', from=5-1, to=5-3]
	\arrow["{a_2}"', from=5-3, to=4-5]
\end{tikzcd}
\end{equation}

\begin{equation}\label{EQ_rewritinglaw_unit1}
\begin{tikzcd}
	& {T_2A} && A \\
	{T_{12}A} && {T_1A} \\
	{T_{21}A} \\
	{T_2A} && A
	\arrow["{a_2}", from=1-2, to=1-4]
	\arrow["{i_1{T_2}}"', from=1-2, to=2-1]
	\arrow["{i_1}"', from=1-4, to=2-3]
	\arrow[""{name=0, anchor=center, inner sep=0},  out=-85, in=35, "1", from=1-4, to=4-3]
	\arrow["{T_1a_2}", from=2-1, to=2-3]
	\arrow["\lambda"', from=2-1, to=3-1]
	\arrow["\xi", between={0.2}{0.8}, Rightarrow, nfold, from=2-3, to=4-1]
	\arrow["{a_1}"', from=2-3, to=4-3]
	\arrow["{T_2a_1}"', from=3-1, to=4-1]
	\arrow["{a_2}"', from=4-1, to=4-3]
	\arrow["{\iota_1}"pos=0.4, between={0.2}{0.9}, Rightarrow, nfold, from=0, to=2-3]
\end{tikzcd}
\ = \ 
\begin{tikzcd}
	& {T_2A} && A \\
	{T_{12}A} \\
	{T_{21}A} \\
	{T_2A} && A
	\arrow["{a_2}", from=1-2, to=1-4]
	\arrow["{i_1{T_2}}"', from=1-2, to=2-1]
	\arrow[""{name=0, anchor=center, inner sep=0}, "1", curve={height=-24pt}, from=1-2, to=4-1]
	\arrow["1", curve={height=-24pt}, from=1-4, to=4-3]
	\arrow["\lambda"', from=2-1, to=3-1]
	\arrow["{T_2a_1}"', from=3-1, to=4-1]
	\arrow["{a_2}"', from=4-1, to=4-3]
	\arrow["{T_2\iota_1}"pos=0.4, between={0.2}{0.9}, Rightarrow, nfold, from=0, to=2-1]
\end{tikzcd}
\end{equation}
\begin{equation}\label{EQ_rewritinglaw_unit2}
\begin{tikzcd}
	{T_1A} && {} & \\
	& {T_{12}A} && {T_1A} \\
	A & {T_{21}A} \\
	& {T_2A} && A
	\arrow["{T_1i_2}"', from=1-1, to=2-2]
	\arrow["1", out=5, in=135, from=1-1, to=2-4]
	\arrow["{a_1}"', from=1-1, to=3-1]
	\arrow["{T_1\iota_2}", between={0.2}{1}, Rightarrow, nfold, from=1-3, to=2-2]
	\arrow["{T_1a_2}"', from=2-2, to=2-4]
	\arrow["\lambda", from=2-2, to=3-2]
	\arrow["\xi", between={0.2}{0.8}, Rightarrow, nfold, from=2-4, to=4-2]
	\arrow["{a_1}", from=2-4, to=4-4]
	\arrow["{i_2}"', from=3-1, to=4-2]
	\arrow["{T_2a_1}", from=3-2, to=4-2]
	\arrow["{a_2}"', from=4-2, to=4-4]
\end{tikzcd}
\quad=\quad
\begin{tikzcd}
	{T_1A} &&& \\
	&&& {T_1A} \\
	A && {} \\
	& {T_2A} && A
	\arrow["1", out=5, in=135, from=1-1, to=2-4]
	\arrow["{a_1}"', from=1-1, to=3-1]
	\arrow["{a_1}", from=2-4, to=4-4]
	\arrow["{i_2}"', from=3-1, to=4-2]
	\arrow["1", out=5, in=135, from=3-1, to=4-4]
	\arrow["{\iota_2}", between={0.2}{1}, Rightarrow, nfold, from=3-3, to=4-2]
	\arrow["{a_2}"', from=4-2, to=4-4]
\end{tikzcd}
\end{equation}
\end{subequations}
We will denote the distributive law as a triple $(\mbba_1,\xi,\mbba_2)$.
\end{defi}
\begin{defi}\label{DEFI_morphismofdistlaws_laxalgs}
A \textit{morphism} between two distributive laws $(\mbba_1', \xi', \mbba_2'), (\mbba_1'', \xi'', \mbba_2'')$ is a triple $(f, \phi_1, \phi_2)$ consisting of a 1-cell $f\colon A' \to A''$ and two 2-cells
\[\begin{tikzcd}
	{T_1A'} && {T_1A''} & {T_2A'} && {T_2A''} \\
	{A'} && {A''} & {A'} && {A''}
	\arrow[""{name=0, anchor=center, inner sep=0}, "{T_1f}", from=1-1, to=1-3]
	\arrow["{a_1'}"', from=1-1, to=2-1]
	\arrow["{a_1''}", from=1-3, to=2-3]
	\arrow[""{name=1, anchor=center, inner sep=0}, "{T_2f}", from=1-4, to=1-6]
	\arrow["{a_2'}"', from=1-4, to=2-4]
	\arrow["{a_2''}", from=1-6, to=2-6]
	\arrow[""{name=2, anchor=center, inner sep=0}, "f"', from=2-1, to=2-3]
	\arrow[""{name=3, anchor=center, inner sep=0}, "f"', from=2-4, to=2-6]
	\arrow["{\phi_1}", between={0.2}{0.8}, Rightarrow, nfold, from=0, to=2]
	\arrow["{\phi_2}", between={0.2}{0.8}, Rightarrow, nfold, from=1, to=3]
\end{tikzcd}\]
such that
\begin{itemize}
\item the pair $(f, \phi_1)\colon \mbba'_1 \to \mbba''_1$ is a lax $T_1$-algebra morphism,
\item the pair $(f, \phi_2)\colon \mbba'_2 \to \mbba''_2$ is a lax $T_2$-algebra morphism, and
\item there is an equality of 2-cells
\end{itemize}
\begin{equation}\label{LUCIE}
\begin{tikzcd}
	{T_{12}A'} && {T_{12}A''} && {T_1A''} \\
	{T_{21}A'} && {T_{21}A''} \\
	{T_2A'} && {T_2A''} && {A''} \\
	&& {A'}
	\arrow["{T_{12}f}", from=1-1, to=1-3]
	\arrow["\lambda"', from=1-1, to=2-1]
	\arrow["{T_1a''_2}", from=1-3, to=1-5]
	\arrow["\lambda"', from=1-3, to=2-3]
	\arrow["{\xi''}", between={0.2}{0.8}, Rightarrow, nfold, from=1-5, to=3-3]
	\arrow["{a_1''}", from=1-5, to=3-5]
	\arrow["{T_{21}f}", from=2-1, to=2-3]
	\arrow["{T_2a'_1}"', from=2-1, to=3-1]
	\arrow["{T_2\phi_1}", between={0.2}{0.8}, Rightarrow, nfold, from=2-3, to=3-1]
	\arrow["{T_2a''_1}", from=2-3, to=3-3]
	\arrow["{T_2f}"{description}, from=3-1, to=3-3]
	\arrow["{a_2'}"', from=3-1, to=4-3]
	\arrow["{a''_2}", from=3-3, to=3-5]
	\arrow["{\phi_2}", Rightarrow, nfold, from=3-3, to=4-3]
	\arrow["f"', from=4-3, to=3-5]
\end{tikzcd}
\ = \
\begin{tikzcd}
	{T_{12}A'} && {T_{12}A''} && {T_1A''} \\
	{T_{21}A'} && {T_1A'} \\
	{T_2A'} &&&& {A''\ .} \\
	&& {A'}
	\arrow["{T_{12}f}", from=1-1, to=1-3]
	\arrow["\lambda"', from=1-1, to=2-1]
	\arrow["{T_1a'_2}"{description}, from=1-1, to=2-3]
	\arrow["{T_1a''_2}", from=1-3, to=1-5]
	\arrow["{T_1\phi_2}", Rightarrow, nfold, from=1-3, to=2-3]
	\arrow["{a_1''}", from=1-5, to=3-5]
	\arrow["{\phi_1}", between={0.2}{0.8}, Rightarrow, nfold, from=1-5, to=4-3]
	\arrow["{T_2a'_1}"', from=2-1, to=3-1]
	\arrow["{T_1f}"{description}, from=2-3, to=1-5]
	\arrow["{\xi'}", between={0.2}{0.8}, Rightarrow, nfold, from=2-3, to=3-1]
	\arrow["{a_1'}", from=2-3, to=4-3]
	\arrow["{a_2'}"', from=3-1, to=4-3]
	\arrow["f"', from=4-3, to=3-5]
\end{tikzcd}
\end{equation}
\end{defi}

\begin{defi}\label{DEFI_2cellofdistrlaws_laxalgs}
A \textit{2-cell} between two morphisms of distributive laws
\[\begin{tikzcd}
	{(\mbba'_1, \xi', \mbba'_2)} && {(\mbba''_1, \xi'', \mbba''_2)}
	\arrow[""{name=0, anchor=center, inner sep=0}, "{(f,\phi_1,\phi_2)}", curve={height=-18pt}, from=1-1, to=1-3]
	\arrow[""{name=1, anchor=center, inner sep=0}, "{(g,\psi_1,\psi_2)}"', curve={height=18pt}, from=1-1, to=1-3]
	\arrow["\alpha", between={0.2}{0.8}, Rightarrow, nfold, from=0, to=1]
\end{tikzcd}\]
is a 2-cell $\alpha\colon f \Rightarrow g$  of $\ck$ that is an algebra 2-cell $\alpha\colon (f,\phi_i) \Rightarrow (g,\psi_i)$ for $i \in \{ 1,2 \}$.
\end{defi}

\begin{nota}
Distributive laws, morphisms between distributive laws, and their 2-cells form a 2-category that we will denote by $\mathrm{Dist}(\lambda)$.
\end{nota}

\begin{pozn}
    Taking $T_1 = T_2 = 1_\ck$ and $\lambda = 1_{1_\ck}$, observe that $\mathrm{Dist}(\id_{\id_\ck})=\mathrm{Dist}(\ck)$ of Notation~\ref{distK}.
\end{pozn}

\subsection{Lifting 2-monads to lax algebras}\label{SEKCE_lifting_monads}

The following is a lax generalization of the well-known fact that a distributive law between 1-monads $T_1, T_2$ induces a lifting of $T_2$ to the 1-category of $T_1$-algebras \cite{distrlaws}.

\begin{theo}\label{THM_lifting_of_T2}
The 2-monad $T_2$ induces a 2-monad $\wT_2$ on the 2-category $\LaxAlg{T_1}$ of lax $T_1$-algebras and their lax morphisms, as follows.
\begin{enumerate}
\item The endo-2-functor part of the 2-monad $\wT_2$ sends a lax $T_1$-algebra $\mbba=(A,a_1,\gamma_1,\iota_1)$ to the lax $T_1$-algebra $\wT_2\mbba$ with the underlying object $T_2A$, the accompanying 1-cell 
\[ T_2 a_1 \circ \lambda_A\colon T_1 T_2 A \to T_2 A,\]
and the following 2-cells.


\[\begin{tikzcd}[row sep=scriptsize]
	{T_{112}A} && {T_{121}A} && {T_{12}A} \\
	\\
	&& {T_{211}A} && {T_{21}A} \\
	\\
	{T_{12}A} && {T_{21}A} && {T_2A}
	\arrow[""{name=0, anchor=center, inner sep=0}, "{T_1\lambda}", from=1-1, to=1-3]
	\arrow["{m_1{T_2}}"', from=1-1, to=5-1]
	\arrow["{T_{12}a_1}", from=1-3, to=1-5]
	\arrow["{\lambda{T_1}}"', from=1-3, to=3-3]
	\arrow["\lambda", from=1-5, to=3-5]
	\arrow[""{name=1, anchor=center, inner sep=0}, "{T_{21}a_1}", from=3-3, to=3-5]
	\arrow[""{name=1p, anchor=center, inner sep=0}, phantom, from=3-3, to=3-5, start anchor=center, end anchor=center]
	\arrow["{T_2m_1}"', from=3-3, to=5-3]
	\arrow["{T_2a_1}", from=3-5, to=5-5]
	\arrow[""{name=2, anchor=center, inner sep=0}, "\lambda"', from=5-1, to=5-3]
	\arrow[""{name=3, anchor=center, inner sep=0}, "{T_2a_1}"', from=5-3, to=5-5]
	\arrow[""{name=3p, anchor=center, inner sep=0}, phantom, from=5-3, to=5-5, start anchor=center, end anchor=center]
	\arrow["{\eqref{EQ_distrlawassoc1}}"{description}, draw=none, from=0, to=2]
	\arrow["{T_2\gamma_1}", between={0.2}{0.8}, Rightarrow, nfold, from=1p, to=3p]
\end{tikzcd}
\qquad
\begin{tikzcd}[sep=scriptsize]
	{T_2A} && {} && \\
	\\
	{T_{12}A} && {T_{21}A} && {T_2A}
	\arrow["{i_1T_2}"', from=1-1, to=3-1]
	\arrow[""{name=0, anchor=center, inner sep=0}, "{T_2i_1}"{description}, from=1-1, to=3-3]
	\arrow["1", curve={height=-24pt}, from=1-1, to=3-5]
	\arrow["{T_2\iota_1}", between={0.2}{0.8}, Rightarrow, nfold, from=1-3, to=3-3]
	\arrow[""{name=1, anchor=center, inner sep=0}, "\lambda"', from=3-1, to=3-3]
	\arrow["{T_2a_1}"', from=3-3, to=3-5]
	\arrow["{\eqref{EQ_distrlawunit1}}"{description}, shift right=5, draw=none, from=0, to=1]
\end{tikzcd}
\]
\item It sends a lax $T_1$-algebra morphism $(f, \phi)\colon \mbba' \to \mbba''$ to $(T_2f, T_2\phi\lambda_{A'})$, with the 2-cell
\[\begin{tikzcd}[sep=scriptsize]
	{T_{12}A'} && {T_{12}A''} \\
	{T_{21}A'} && {T_{21}A''} \\
	{T_2A'} && {T_2A'' .}
	\arrow["{T_{12}f}", from=1-1, to=1-3]
	\arrow["\lambda_{A'}"', from=1-1, to=2-1]
	\arrow["\lambda_{A''}", from=1-3, to=2-3]
	\arrow[""{name=0, anchor=center, inner sep=0}, "{T_{21}f}", from=2-1, to=2-3]
	\arrow["{T_2a'}"', from=2-1, to=3-1]
	\arrow["{T_2a''}", from=2-3, to=3-3]
	\arrow[""{name=1, anchor=center, inner sep=0}, "{T_2f}"', from=3-1, to=3-3]
	\arrow["{T_2\phi}", between={0.2}{0.8}, Rightarrow, nfold, from=0, to=1]
\end{tikzcd}\]
\item It sends an algebra 2-cell $\alpha\colon (f,\phi) \Rightarrow (g, \psi)$ to the 2-cell $T_2\alpha$.
\item The components of the multiplication $\widetilde{m}_2\colon (\wT_2)^2 \Rightarrow \wT_2$ and the unit $\widetilde{i}_2\colon 1 \Rightarrow \wT_2$ evaluated at a lax $T_1$-algebra $\mbba = (A,a_1, \gamma_1, \iota_1)$, are strict morphisms of lax algebras whose 1-cell components are $m_2$, $i_2$ evaluated at the object $A$.

\end{enumerate}
\end{theo}
\begin{proof}
    The proof is straightforward but technical, we therefore include it in Appendix \ref{sekce_appendix}.
\end{proof}

\begin{pozn}\label{lifty na ostatni kategorie algeber}
    Modifying the proof, one may observe that the 2-monad $T_2$ lifts in a similar way to the 2-categories $\LaxAlgc{T_1}$, $\ColaxAlg{T_1}$, and $\ColaxAlgc{T_1}$ of (co)lax $T_1$-algebras and their (co)lax morphisms.
\end{pozn}

\begin{theo}\label{lax distr laws as lax algebras}
The 2-category $\mathrm{Dist}(\lambda)$ of distributive laws is isomorphic to the 2-category $\LaxAlg{\widetilde{T}_2}$ of lax algebras for the lifted 2-monad $\widetilde{T}_2$ on $\LaxAlg{T_1}$ from~Theorem \ref{THM_lifting_of_T2}.
\end{theo}
\begin{proof}

A lax $\widetilde{T}_2$-algebra consists of the following data.
\begin{itemize}
    \item A lax $T_1$-algebra $\mbba_1 := (A, a_1, \gamma_1, \iota_1)$.
    \item A lax morphism $(a_2, \xi)\colon \widetilde{T}_2\mbba_1 \to \mbba_1$ of $T_1$-algebras.
    \item Algebra 2-cells $\gamma_2, \iota_2$ between morphisms of lax $T_1$-algebras:

\[\begin{tikzcd}[labels={font=\footnotesize}]
	{\wT_2^2\mbba_1} & {} & {\wT_2\mbba_1} \\
	{\wT_2\mbba_1} & {} & {\mbba_1}
	\arrow["{\wT_2(a_2,\xi)}", from=1-1, to=1-3]
	\arrow["{\widetilde{m}_2}"', from=1-1, to=2-1]
	\arrow["{\gamma_2}", between={0.2}{0.8}, Rightarrow, nfold, from=1-2, to=2-2]
	\arrow["{(a_2,\xi)}", from=1-3, to=2-3]
	\arrow["{(a_2,\xi)}"', from=2-1, to=2-3]
\end{tikzcd}
\qquad
\begin{tikzcd}[labels={font=\footnotesize}]
	{\mbba_1} & \\
	{\wT_2\mbba_1} & {\mbba_1}
	\arrow["{\widetilde{i}_2}"', from=1-1, to=2-1]
	\arrow[""{name=0, anchor=center, inner sep=0}, "1", from=1-1, to=2-2]
	\arrow["{(a_2, \xi)}"', from=2-1, to=2-2]
	\arrow["{\iota_2}"', between={0.2}{0.9}, Rightarrow, nfold, from=0, to=2-1]
\end{tikzcd}\]

\end{itemize}

These data correspond exactly to those of a lax $T_1$-algebra~$\mbba_1 = (A,a_1, \gamma_1, \iota_1)$, a lax $T_2$-algebra $(A,a_2, \gamma_2, \iota_2)$, and a distributive law $\xi$ between them. Indeed, the fact that $(a_2, \xi)$ is a lax morphism of $T_1$-algebras corresponds to equations \eqref{EQ_rewritinglaw_assoc1} and \eqref{EQ_rewritinglaw_unit1}, and the algebra 2-cell equations for $\gamma_2, \iota_2$ correspond to equations \eqref{EQ_rewritinglaw_assoc2} and \eqref{EQ_rewritinglaw_unit2}.

Consider two lax $\wT_2$-algebras $\big(\mbba_1', (a_2',\xi'), \gamma_2', \iota_2'\big)$, $\big(\mbba_1'', (a_2'',\xi''), \gamma_2'', \iota_2''\big)$.
A lax $\wT_2$-algebra morphism consists of the following.
\begin{itemize}
    \item A lax $T_1$-algebra morphism $(f, \phi_1)\colon \mbba_1' \to \mbba_1''$.
    \item A $T_1$-algebra 2-cell
\[\begin{tikzcd}
	{\wT_2 \mbba_1'} && {\wT_2 \mbba_1''} \\
	{\mbba_1'} && {\mbba_1''\ .}
	\arrow[""{name=0, anchor=center, inner sep=0}, "{\wT_2 (f,\phi_1)}", from=1-1, to=1-3]
	\arrow[""{name=0p, anchor=center, inner sep=0}, phantom, from=1-1, to=1-3, start anchor=center, end anchor=center]
	\arrow["{(a_2',\xi')}"', from=1-1, to=2-1]
	\arrow["{(a_2'',\xi'')}", from=1-3, to=2-3]
	\arrow[""{name=1, anchor=center, inner sep=0}, "{(f,\phi_1)}"', from=2-1, to=2-3]
	\arrow[""{name=1p, anchor=center, inner sep=0}, phantom, from=2-1, to=2-3, start anchor=center, end anchor=center]
	\arrow["{\phi_2}", between={0.2}{0.8}, Rightarrow, nfold, from=0p, to=1p]
\end{tikzcd}\]
\end{itemize}
These data correspond to a morphism $(f,\phi_1, \phi_2)\colon (\mbba_1', \xi', \mbba_2') \to (\mbba_1'', \xi'', \mbba_2'')$ in $\mathrm{Dist}(\lambda)$. Indeed, the lax $\wT_2$-algebra morphism axioms \eqref{laxmor_assoc}, \eqref{laxmor_unit} correspond to lax $T_2$-algebra morphism axioms, and the 2-cell axiom \eqref{alg_2cell} for $\phi_2$ corresponds to the compatibility axiom \eqref{LUCIE}.

Finally, a $\wT_2$-algebra 2-cell $\alpha\colon ((f,\phi_1), \phi_2) \Rightarrow ((g,\psi_1), \psi_2)$ is a 2-cell in $\LaxAlg{T_1}$ satisfying the $\wT_2$-algebra 2-cell axiom. This axiom precisely means that $\alpha\colon (f,\phi_2) \Rightarrow (g,\psi_2)$ is a $T_2$-algebra 2-cell, and so $\alpha$ is a 2-cell in $\mathrm{Dist}(\lambda)$.
\end{proof}

\noindent Expanding upon Proposition \ref{PROP_monads_in_para}, we offer another justification for the axioms involved in Definition~\ref{DEFI_rewriting_law}.

\begin{prop}\label{PROP_distrlaw_justifikace}
We have the following correspondence regarding distributive laws of monads and distributive laws of lax algebras:
\begin{itemize}
\item A distributive law between monads in the 2-category $\hck$ consists precisely of two 2-monads $T_1, T_2$ on $\ck$, a 2-distributive law $\lambda\colon T_1 T_2 \Rightarrow T_2 T_1$ and a triple $(\mbba_1, \xi, \mbba_2)$ of lax algebras equipped with a distributive law.

\item A morphism $(f, \phi_1, \phi_2)\colon (\mbba_1', \xi', \mbba_2') \to (\mbba_1'', \xi'', \mbba_2'')$ in $\mathrm{Dist}(\lambda)$ corresponds precisely to the morphism in $\mathrm{Dist}(\hck)$ where the 1-cell component is $(1_\ck, f\colon A' \to A'')$ and the 2-cell components are as follows:
\begin{equation}\label{lucka_ve_vidni}
\begin{tikzcd}
	{A'} && {A''} && {A'} && {A''} \\
	{A'} && {A''} && {A'} && {A''}
	\arrow[""{name=0, anchor=center, inner sep=0}, "{(1_\ck, f)}", from=1-1, to=1-3]
	\arrow["{(T_1, a_1')}"', from=1-1, to=2-1]
	\arrow["{(T_1, a_1'')}", from=1-3, to=2-3]
	\arrow[""{name=1, anchor=center, inner sep=0}, "{(1_\ck, f)}", from=1-5, to=1-7]
	\arrow["{(T_2, a_2')}"', from=1-5, to=2-5]
	\arrow["{(T_2, a_2'')}", from=1-7, to=2-7]
	\arrow[""{name=2, anchor=center, inner sep=0}, "{(1_\ck, f)}"', from=2-1, to=2-3]
	\arrow[""{name=3, anchor=center, inner sep=0}, "{(1_\ck, f)}"', from=2-5, to=2-7]
	\arrow["{(1_{T_1}, \phi_1)}", between={0.2}{0.8}, Rightarrow, nfold, from=0, to=2]
	\arrow["{(1_{T_2}, \phi_2)}", between={0.2}{0.8}, Rightarrow, nfold, from=1, to=3]
\end{tikzcd}
\end{equation}
\item A 2-cell $\alpha\colon (f, \phi_1, \phi_2) \Rightarrow (g, \psi_1, \psi_2)$ in $\mathrm{Dist}(\lambda)$ corresponds to a 2-cell in $\mathrm{Dist}(\hck)$ of the form:
\[ (1_{1_\ck}, \alpha)\colon ((1_\ck, f), (1_{T_1}, \phi_1), (1_{T_2}, \phi_2)) \Rightarrow ((1_\ck, g), (1_{T_1}, \psi_1), (1_{T_2}, \psi_2)).\]
\end{itemize}
\end{prop}
\begin{proof}
Let $(T_1, \mbba_1)$, $(T_2, \mbba_2)$ be monads in $\hck$. The data of a 2-cell:
\[ (\lambda, \xi)\colon (T_1, a_1) \circ (T_2, a_2) \Rightarrow (T_2, a_2) \circ (T_1, a_1),\]

amount to a 2-natural transformation $\lambda\colon T_{12} \Rightarrow T_{21}$ and a 2-cell $\xi$ as in \eqref{2-cell xi}. The equations \eqref{EQ_distrlawassoc1}, \eqref{EQ_distrlawassoc2}, \eqref{EQ_distrlawunit1}, \eqref{EQ_distrlawunit2} translate to both the corresponding 2-distributive law equations for $\lambda\colon T_{12} \Rightarrow T_{21}$, and the equations \eqref{EQ_rewritinglaw_assoc1}, \eqref{EQ_rewritinglaw_assoc2}, \eqref{EQ_rewritinglaw_unit1}, \eqref{EQ_rewritinglaw_unit2}.

The verification on 1-cells follows from the fact that the equation \eqref{distrlawmor} corresponds to equation \eqref{LUCIE}. The verification on 2-cells is immediate.
\end{proof}

We end the section with an observation concerning invertible 2-distributive laws:

\begin{prop}\label{Za okny krasny podzim.}
    Assume that the 2-distributive law $\lambda\colon T_1 T_2 \Rightarrow T_2 T_1$ is invertible in each component.
    \begin{itemize}
\item The inverse $\lambda^{-1}\colon T_2 T_1 \Rightarrow T_1 T_2$ is also a 2-distributive law.
\item Denoting by $\widetilde{T}_1$ the lift of $T_1$ to $\LaxAlgc{T_2}$ induced by $\lambda^{-1}$, the 2-categories $\LaxAlgc{\wT_2}$ and $\LaxAlg{\widetilde{T}_1}$ are isomorphic (note the usage of colax morphisms here). An object of $\LaxAlg{\widetilde{T}_1}$ consists of a lax $T_2$-algebra $\mbba_2$, a colax $T_2$-morphism $(a_1,\zeta)\colon\widetilde{T}_1\mbba_2\to\mbba_2$ and algebra 2-cells $\gamma_1,\iota_1$; we record it as the triple $(\mbba_2,\zeta,\mbba_1)$. Identifying $\LaxAlgc{\wT_2}$ via Theorem~\ref{lax distr laws as lax algebras}, the assignment on objects is
\begin{align*}
    (\mbba_1, \xi, \mbba_2) &\mapsto (\mbba_2, \xi \lambda^{-1}_A, \mbba_1),
\end{align*}
which in diagrams means
\[\begin{tikzcd}
	{T_{12}A} && {T_1A} \\
	{T_{21}A} \\
	{T_2A} && A
	\arrow["{T_1a_2}", from=1-1, to=1-3]
	\arrow["\lambda_A"', from=1-1, to=2-1]
	\arrow["\xi", between={0.2}{0.8}, Rightarrow, nfold, from=1-3, to=3-1]
	\arrow["{a_1}", from=1-3, to=3-3]
	\arrow["{T_2a_1}"', from=2-1, to=3-1]
	\arrow["{a_2}"', from=3-1, to=3-3]
\end{tikzcd}
\mapsto 
\begin{tikzcd}
	{T_{21}A} && {T_2A} \\
	{T_{12}A} \\
	{T_1A} && A,
	\arrow["{T_2a_1}", from=1-1, to=1-3]
	\arrow["{\lambda^{-1}_A}"', from=1-1, to=2-1]
	\arrow["{a_2}", from=1-3, to=3-3]
	\arrow["{T_1a_2}"', from=2-1, to=3-1]
	\arrow["{\xi \lambda^{-1}_A}"', between={0.2}{0.8}, Rightarrow, nfold, from=3-1, to=1-3]
	\arrow["{a_1}"', from=3-1, to=3-3]
\end{tikzcd}\]
and further on 1-cells and 2-cells:
\begin{align*}
    (f,\phi_1,\phi_2) &\mapsto (f,\phi_2, \phi_1),\\
    \alpha &\mapsto \alpha.
\end{align*}
\end{itemize}
\end{prop}
\begin{proof}
    The proof is routine; see Appendix \ref{odporny_pocasi_venku}.
\end{proof}

\begin{pozn}
Analyzing the above proof, observe that in the case where $\lambda\colon T_1 T_2 \Rightarrow T_2 T_1$ is invertible, the triple $(\mbba_1, \xi, \mbba_2)$ may be defined closer to the spirit of Definition \ref{Katka_jeste_spi}. It can be defined as two lax algebras and a 2-cell $\xi$ in $\ck$ such that:
\begin{itemize}
\item $(a_2, \xi)\colon \wT_2 \mbba_1 \to \mbba_1$ is a lax morphism of $T_1$-algebras,
\item $(a_1, \xi \lambda^{-1}_A)\colon \wT_1 \mbba_2 \to \mbba_2$ is a colax morphism of $T_2$-algebras.
\end{itemize}
\end{pozn}

\begin{pozn}\label{Stale jeste spi.}
The versions of Theorem \ref{THM_lifting_of_T2} and \ref{lax distr laws as lax algebras} that involve pseudo monads and pseudo algebras have been described in \cite[Proposition 3.2, Section 4]{distlawspsmonads2}. A version of Proposition \ref{Za okny krasny podzim.} involving 2-monads and normal lax algebras has been described in \cite[Proposition 9]{MT2}.
\end{pozn}

\section{The composite lax algebra}\label{SEKCE_composite2monad}

As in Theorem \ref{PROP_composite_monad}, there is a composite 2-monad $(T_{21}, m, i)$ on the 2-category $\ck$, where $T_{21} := T_2 \circ T_1$ and the multiplication and unit are given as follows:
\[\begin{tikzcd}
	{m_A:=} & {T_{2121}A} && {T_{2211}A} && {T_{211}A} && {T_{21}A}, \\
	{i_A:=} & A && {T_2A} && {T_{21}A}.
	\arrow["{T_2\lambda T_1}", from=1-2, to=1-4]
	\arrow["{m_2 T_{11}}", from=1-4, to=1-6]
	\arrow["{T_2 m_1}", from=1-6, to=1-8]
	\arrow["{i_2}", from=2-2, to=2-4]
	\arrow["{T_2 i_1}", from=2-4, to=2-6]
\end{tikzcd}\]

The following generalizes the second part of Theorem \ref{PROP_composite_monad} to arbitrary 2-monads with a 2-distributive law. Note that Theorem \ref{PROP_composite_monad} is used in the proof, so it is not recovered as a special case.

\begin{theo}\label{velkej hajzl}
There is a \textit{composite algebra} 2-functor $\LaxAlg{\wT_2} \to \LaxAlg{T_{21}}$ defined as follows.
\begin{itemize}
    \item A distributive law $(\mbba_1, \xi, \mbba_2)$ is sent to a lax $T_{21}$-algebra $(A, a_2 \circ T_2a_1, \gamma, \iota)$, whose associator and unitor are given as follows:
\[\gamma :=\quad \begin{tikzcd}
	{T_{2121}A} && {T_{212}A} &&&& {T_{21}A} \\
	{T_{2211}A} && {T_{221}A} \\
	\\
	{T_{211}A} && {T_{21}A} & {T_{22}A} &&& {T_2A} \\
	\\
	{T_{21}A} &&& {T_2A} &&& A
	\arrow["{T_{212}a_1}", from=1-1, to=1-3]
	\arrow["{T_2\lambda{T_1}}"', from=1-1, to=2-1]
	\arrow[""{name=0, anchor=center, inner sep=0}, "{T_{21}a_2}", from=1-3, to=1-7]
	\arrow[""{name=0p, anchor=center, inner sep=0}, phantom, from=1-3, to=1-7, start anchor=center, end anchor=center]
	\arrow["{T_2\lambda}", from=1-3, to=2-3]
	\arrow["{T_2a_1}", from=1-7, to=4-7]
	\arrow["{T_{221}a_1}", from=2-1, to=2-3]
	\arrow["{m_2{T_{11}}}"', from=2-1, to=4-1]
	\arrow["{m_2{T_1}}"{description}, from=2-3, to=4-3]
	\arrow["{T_{22}a_1}", from=2-3, to=4-4]
	\arrow["{T_{21}a_1}", from=4-1, to=4-3]
	\arrow[""{name=1, anchor=center, inner sep=0}, draw=none, from=4-1, to=4-4]
	\arrow["{T_2m_1}"', from=4-1, to=6-1]
	\arrow[""{name=2, anchor=center, inner sep=0}, draw=none, from=4-3, to=4-7]
	\arrow[""{name=2p, anchor=center, inner sep=0}, phantom, from=4-3, to=4-7, start anchor=center, end anchor=center]
	\arrow["{T_2a_1}"', from=4-3, to=6-4]
	\arrow[""{name=3, anchor=center, inner sep=0}, "{T_2a_2}"{description}, from=4-4, to=4-7]
	\arrow[""{name=3p, anchor=center, inner sep=0}, phantom, from=4-4, to=4-7, start anchor=center, end anchor=center]
	\arrow["{m_2}"{description}, from=4-4, to=6-4]
	\arrow["{a_2}", from=4-7, to=6-7]
	\arrow[""{name=4, anchor=center, inner sep=0}, "{T_2a_1}"', from=6-1, to=6-4]
	\arrow[""{name=5, anchor=center, inner sep=0}, "{a_2}"', from=6-4, to=6-7]
	\arrow[""{name=5p, anchor=center, inner sep=0}, phantom, from=6-4, to=6-7, start anchor=center, end anchor=center]
	\arrow["{T_2 \xi}", between={0.2}{0.8}, Rightarrow, nfold, from=0p, to=2p]
	\arrow["{T_2\gamma_1}"', between={0.2}{0.8}, Rightarrow, nfold, from=1, to=4]
	\arrow["{\gamma_2}", between={0.2}{0.8}, Rightarrow, nfold, from=3p, to=5p]
\end{tikzcd}\]

\[\iota :=\quad
\begin{tikzcd}
	A && {} && A \\
	{T_2A} & {} & {T_2A} \\
	{T_{21}A} & {}
	\arrow["1", from=1-1, to=1-5]
	\arrow["{i_2}"', from=1-1, to=2-1]
	\arrow["{\iota_2}"', between={0.2}{0.8}, Rightarrow, nfold, from=1-3, to=2-3]
	\arrow["1", from=2-1, to=2-3]
	\arrow["{T_2i_1}"', from=2-1, to=3-1]
	\arrow["{T_2\iota_1}"'{pos=0.1}, between={0}{0.3}, Rightarrow, nfold, from=2-2, to=3-2]
	\arrow["{a_2}"', from=2-3, to=1-5]
	\arrow["{T_2a_1}"', from=3-1, to=2-3]
\end{tikzcd}\]
\item The 2-functor sends a morphism $(f,\phi_1,\phi_2)\colon (\mbba_1', \xi', \mbba_2') \to (\mbba_1'', \xi'', \mbba_2'')$ to a lax morphism $(f,\phi)$ of $T_{21}$-algebras with the 2-cell 
\[\phi:=\quad\begin{tikzcd}
	{T_{21}A'} && {T_{21}A''} \\
	{T_2A'} && {T_2A''} \\
	{A'} && {A''}
	\arrow[""{name=0, anchor=center, inner sep=0}, "{T_{21}f}", from=1-1, to=1-3]
	\arrow["{T_2a_1'}"', from=1-1, to=2-1]
	\arrow["{T_2a''_1}", from=1-3, to=2-3]
	\arrow[""{name=1, anchor=center, inner sep=0}, "{T_2f}"{description}, from=2-1, to=2-3]
	\arrow["{a_2'}"', from=2-1, to=3-1]
	\arrow["{a_2''}", from=2-3, to=3-3]
	\arrow[""{name=2, anchor=center, inner sep=0}, "f"', from=3-1, to=3-3]
	\arrow["{T_2\phi_1}", between={0.2}{0.8}, Rightarrow, nfold, from=0, to=1]
	\arrow["{\phi_2}", between={0.2}{0.8}, Rightarrow, nfold, from=1, to=2]
\end{tikzcd}\]
\item The 2-functor sends a 2-cell $\alpha$ of distributive laws to the 2-cell $\alpha$.
\end{itemize}
\end{theo}
\begin{proof}

Using Theorem \ref{lax distr laws as lax algebras} and Proposition \ref{PROP_distrlaw_justifikace}, observe that the 2-category $\LaxAlg{\wT_2}$ is canonically a sub-2-category of $\mathrm{Dist}(\hck) \cong \mathrm{Mnd}(\mathrm{Mnd}(\hck))$. The composite algebra 2-functor of this statement is exactly the restriction of the composite monad 2-functor of Theorem \ref{PROP_composite_monad}.

Indeed, a distributive law $(\mbba_1, \xi, \mbba_2)$, which corresponds to a distributive law in $\hck$:
\[ (\lambda, \xi)\colon (T_1, a_1) \circ (T_2, a_2) \Rightarrow (T_2, a_2) \circ (T_1, a_1)\]
is sent to a monad on the object $A$, whose 1-cell is 
$$T=(T_2 \circ T_1, a_2 \circ T_2 a_1),$$
and whose multiplication and unit are the 2-cell composites
\[(m,\gamma):=\quad\begin{tikzcd}
	A && A && A && A && A\ ,\\
	&& {} && A && {}
	\arrow["{(T_1, a_1)}", from=1-1, to=1-3]
	\arrow["{(T_1, a_1)}"', curve={height=18pt}, from=1-1, to=2-5]
	\arrow["{(T_2, a_2)}", from=1-3, to=1-5]
	\arrow["{(m_1, \gamma_1)}"'{pos=0.35}, between={0}{0.7}, Rightarrow, nfold, from=1-3, to=2-3]
	\arrow["{(T_1, a_1)}"{description,pos=0.45}, from=1-3, to=2-5]
	\arrow["{(T_1, a_1)}", from=1-5, to=1-7]
	\arrow["{(\lambda, \xi)}", Rightarrow, nfold, from=1-5, to=2-5]
	\arrow["{(T_2, a_2)}", from=1-7, to=1-9]
	\arrow["{(m_2, \gamma_2)}"{pos=0.35}, between={0}{0.7}, Rightarrow, nfold, from=1-7, to=2-7]
	\arrow["{(T_2, a_2)}"{description,pos=0.55}, from=2-5, to=1-7]
	\arrow["{(T_2, a_2)}"', curve={height=18pt}, from=2-5, to=1-9]
\end{tikzcd}\]
\[(i,\iota):=\quad\begin{tikzcd}
	A && A && A\ .
	\arrow[""{name=0, anchor=center, inner sep=0}, "{(T_1, a_1)}"',curve={height=16pt},from=1-1, to=1-3]
	\arrow[""{name=1, anchor=center, inner sep=0}, "{1_A}", curve={height=-16pt}, from=1-1, to=1-3]
	\arrow[""{name=2, anchor=center, inner sep=0}, "{(T_2, a_2)}"',curve={height=16pt}, from=1-3, to=1-5]
	\arrow[""{name=3, anchor=center, inner sep=0}, "{1_A}", curve={height=-16pt}, from=1-3, to=1-5]
	\arrow["{(i_1, \iota_1)}"', between={0.2}{0.8}, Rightarrow, nfold, from=1, to=0]
	\arrow["{(i_2, \iota_2)}"', between={0.2}{0.8}, Rightarrow, nfold, from=3, to=2]
\end{tikzcd}\]
Observe that this indeed gives the pair whose first component is the 2-monad $(T_{21},m,i)$ and whose second component is a lax $T_{21}$-algebra whose 2-cells have been described in the statement of this theorem.

Likewise, a morphism as in \eqref{lucka_ve_vidni} is sent to a monad morphism whose accompanying 1-cell is $(1_\ck, f)$, and whose 2-cell is:
\[\begin{tikzcd}
	{A'} && {A''} \\
	{A'} && {A''} \\
	{A'} && {A''}
	\arrow[""{name=0, anchor=center, inner sep=0}, "{(1_\ck,f)}", from=1-1, to=1-3]
	\arrow["{(T_1,a_1')}"', from=1-1, to=2-1]
	\arrow["{(T_1,a_1'')}", from=1-3, to=2-3]
	\arrow[""{name=1, anchor=center, inner sep=0}, "{(1_\ck,f)}"{description}, from=2-1, to=2-3]
	\arrow["{(T_2,a_2')}"', from=2-1, to=3-1]
	\arrow["{(T_2,a_2'')}", from=2-3, to=3-3]
	\arrow[""{name=2, anchor=center, inner sep=0}, "{(1_\ck,f)}"', from=3-1, to=3-3]
	\arrow["{(1_{T_1}, \phi_1)}", between={0.2}{0.8}, Rightarrow, nfold, from=0, to=1]
	\arrow["{(1_{T_2}, \phi_2)}", between={0.2}{0.8}, Rightarrow, nfold, from=1, to=2]
\end{tikzcd}\]
This gives the lax morphism $(f, \phi)$ of $T_{21}$-algebras, as described in the statement. The same is true for the assignment on 2-cells.
\end{proof}

\begin{pozn}
The composite algebra 2-functor of Theorem~\ref{velkej hajzl} is not a (bi)equivalence in general. For a counterexample, let $T_1={\id}_{\cat}$ be the identity 2-monad, and let $T_2=\jed$ be the constant monad whose value is the terminal category $\jed$, cf.~Examples~\ref{example:pointed} and \ref{Katka prijede az zitra odpoledne}. For a fixed category $\C$ a lax $T_1$-algebra is a monad on $\C$, and a lax $T_2$-algebra chooses a terminal object of $\C$. In this case, any pair of lax $T_i$-algebras admits a unique distributive law. The composite 2-monad is $T_{21}=\jed$, and so the composite algebras forget the monad part.

This is in contrast to the situation involving pseudo algebras and pseudo morphisms, see~\cite[Theorem 6.6]{distlawspsmonads2}.
\end{pozn}

\begin{pozn}
    Observe that even when we take a triple $(\mbba_1, \xi, \mbba_2)$ where both algebras are strict, the composite $T_{21}$-algebra need not be strict. A natural example is given by any strict monoidal category with a non-identity braiding, see Example \ref{bimoduly}.
\end{pozn}
\section{Distributivity of colax and lax algebras}
\label{SEKCE_mixed_rewriting_laws}

The mixed distributive laws were introduced for invertible 2-distributive laws $\lambda$ and normal algebras in~\cite[Section~3]{MT2}, there called mixed lax rewriting rules. We present the non-invertible and non-normal~variant.
\begin{defi}\label{DEFI_mixed_rewriting_law}
Let $(A, a_1, \gamma_1, \iota_1)$ be a colax $T_1$-algebra, $(A, a_2, \gamma_2, \iota_2)$ be a lax $T_2$-algebra, and let $\xi$ be a 2-cell
\[    \begin{tikzcd}
	{T_{12}A} && {T_1A} \\
	{T_{21}A} \\
	{T_2A} && A \ .
	\arrow[""{name=0, anchor=center, inner sep=0}, "{T_1a_2}", from=1-1, to=1-3]
	\arrow["{\lambda}"', from=1-1, to=2-1]
	\arrow["{a_1}", from=1-3, to=3-3]
	\arrow["{T_2a_1}"', from=2-1, to=3-1]
	\arrow[""{name=1, anchor=center, inner sep=0}, "{a_2}"', from=3-1, to=3-3]
	\arrow["\xi", between={0.2}{0.8}, Rightarrow, nfold, from=1-3, to=3-1]
\end{tikzcd}
\]
We say that the 2-cell $\xi$ is a \textit{mixed distributive law} of a colax $T_1$-algebra over a lax $T_2$-algebra if it satisfies the following equalities \eqref{EQ_mixed_rewritinglaw_assoc1}--\eqref{EQ_mixed_rewritinglaw_unit2} of 2-cells, involving associators and unitors.
\begin{equation}\label{EQ_mixed_rewritinglaw_assoc1}
\begin{tikzcd}[row sep={4.5em,between origins},
  column sep={5em,between origins}]
	& {T_{11}A} && {T_{1}A} \\
	{T_{112}A} \\
	{T_{121}A} & {T_{1}A} && A \\
	{T_{12}A} & {T_{21}A} & {T_2A}
	\arrow["{m_1}", from=1-2, to=1-4]
	\arrow["{T_1a_1}", from=1-2, to=3-2]
	\arrow["{T_1\xi}"{description}, between={0.2}{0.8}, Rightarrow, nfold, from=1-2, to=4-1]
	\arrow["{\gamma_1}", between={0.2}{0.8}, Rightarrow, nfold, from=1-4, to=3-2]
	\arrow["{a_1}", from=1-4, to=3-4]
	\arrow["{T_{11}a_2}", from=2-1, to=1-2]
	\arrow["{T_1 \lambda}"', from=2-1, to=3-1]
	\arrow["{T_{12}a_1}"', from=3-1, to=4-1]
	\arrow["{a_1}"', from=3-2, to=3-4]
	\arrow["\xi", between={0.1}{0.9}, Rightarrow, nfold, from=3-2, to=4-3]
	\arrow["{T_1a_2}"{description}, from=4-1, to=3-2]
	\arrow["\lambda"', from=4-1, to=4-2]
	\arrow["{T_2a_1}"', from=4-2, to=4-3]
	\arrow["{a_2}"', from=4-3, to=3-4]
\end{tikzcd}
=
\begin{tikzcd}[row sep={4.5em,between origins},
  column sep={5em,between origins}]
	& {T_{11}A} && {T_{1}A} \\
	{T_{112}A} && {T_{12}A} \\
	{T_{121}A} & {T_{211}A} & {T_{21}A} & A \\
	{T_{12}A} & {T_{21}A} & {T_2A}
	\arrow["{m_1}", from=1-2, to=1-4]
	\arrow["{a_1}", from=1-4, to=3-4]
	\arrow["\xi", between={0.3}{0.7}, Rightarrow, nfold, from=1-4, to=4-3]
	\arrow["{T_{11}a_2}", from=2-1, to=1-2]
	\arrow["{m_1{T_2}}"', from=2-1, to=2-3]
	\arrow["{T_1 \lambda}"', from=2-1, to=3-1]
	\arrow["{T_1a_2}", from=2-3, to=1-4]
	\arrow["\lambda", from=2-3, to=3-3]
	\arrow["{\lambda{T_1}}", from=3-1, to=3-2]
	\arrow["{T_{12}a_1}"', from=3-1, to=4-1]
	\arrow["{T_2m_1}", from=3-2, to=3-3]
	\arrow["{T_{21}a_1}"', from=3-2, to=4-2]
	\arrow["{T_2\gamma_1}"', between={0.1}{0.9}, Rightarrow, nfold, from=3-3, to=4-2]
	\arrow["{T_2a_1}", from=3-3, to=4-3]
	\arrow["\lambda"', from=4-1, to=4-2]
	\arrow["{T_2a_1}"', from=4-2, to=4-3]
	\arrow["{a_2}"', from=4-3, to=3-4]
\end{tikzcd}
\end{equation}
\begin{equation}\label{EQ_mixed_rewritinglaw_assoc2}
\begin{tikzcd}
	&& {T_{12}A} && {T_1A} \\
	{T_{122}A} && {T_{12}A} \\
	{T_{212}A} \\
	{T_{221}A} && {T_{21}A} && A \\
	{T_{22}A} && {T_2A}
	\arrow["{T_1a_2}", from=1-3, to=1-5]
	\arrow["{T_1\gamma_2}", Rightarrow, nfold, from=1-3, to=2-3]
	\arrow["{a_1}"', from=1-5, to=4-5]
	\arrow["\xi", between={0.2}{0.8}, Rightarrow, nfold, from=1-5, to=5-3]
	\arrow["{T_{12}a_2}", from=2-1, to=1-3]
	\arrow["{T_1m_2}"', from=2-1, to=2-3]
	\arrow["{\lambda{T_2}}"', from=2-1, to=3-1]
	\arrow["{T_1a_2}"', from=2-3, to=1-5]
	\arrow["\lambda"', from=2-3, to=4-3]
	\arrow["{T_2\lambda}"', from=3-1, to=4-1]
	\arrow["{m_2{T_1}}", from=4-1, to=4-3]
	\arrow["{T_{22}a_1}"', from=4-1, to=5-1]
	\arrow["{T_2a_1}"', from=4-3, to=5-3]
	\arrow["{m_2}"', from=5-1, to=5-3]
	\arrow["{a_2}"', from=5-3, to=4-5]
\end{tikzcd}
= 
\begin{tikzcd}
	&& {T_{12}A} && {T_1A} \\
	{T_{122}A} && {T_{21}A} \\
	{T_{212}A} \\
	{T_{221}A} && {T_2A} && A \\
	{T_{22}A} && {T_2A}
	\arrow["{T_1a_2}", from=1-3, to=1-5]
	\arrow["\lambda"', from=1-3, to=2-3]
	\arrow["\xi", between={0.2}{0.8}, Rightarrow, nfold, from=1-5, to=4-3]
	\arrow["{a_1}"', from=1-5, to=4-5]
	\arrow["{T_{12}a_2}", from=2-1, to=1-3]
	\arrow["{\lambda{T_2}}"', from=2-1, to=3-1]
	\arrow["{T_2a_1}"{description}, from=2-3, to=4-3]
	\arrow["{T_2 \xi}", between={0.2}{0.8}, Rightarrow, nfold, from=2-3, to=5-1]
	\arrow["{T_{21}a_2}"{description}, from=3-1, to=2-3]
	\arrow["{T_2\lambda}"', from=3-1, to=4-1]
	\arrow["{T_{22}a_1}"', from=4-1, to=5-1]
	\arrow["{a_2}", from=4-3, to=4-5]
	\arrow["{\gamma_2}", Rightarrow, nfold, from=4-3, to=5-3]
	\arrow["{T_2a_2}"{description}, from=5-1, to=4-3]
	\arrow["{m_2}"', from=5-1, to=5-3]
	\arrow["{a_2}"', from=5-3, to=4-5]
\end{tikzcd}
\end{equation}
\begin{equation}\label{EQ_mixed_rewritinglaw_unit1}
\begin{tikzcd}
	{T_2A} && A & \\
	& {T_{12}A} && {T_1A} \\
	{} & {T_{21}A} \\
	& {T_2A} && A
	\arrow["{a_2}", from=1-1, to=1-3]
	\arrow["{i_1T_2}", from=1-1, to=2-2]
	\arrow["1"', curve={height=18pt}, from=1-1, to=4-2]
	\arrow["{i_1}", from=1-3, to=2-4]
	\arrow["{T_1a_2}", from=2-2, to=2-4]
	\arrow["{T_2\iota_1}"'{pos=0.1}, between={0}{0.45}, Rightarrow, nfold, from=2-2, to=3-1]
	\arrow["\lambda", from=2-2, to=3-2]
	\arrow["\xi", between={0.2}{0.8}, Rightarrow, nfold, from=2-4, to=4-2]
	\arrow["{a_1}", from=2-4, to=4-4]
	\arrow["{T_2a_1}", from=3-2, to=4-2]
	\arrow["{a_2}"', from=4-2, to=4-4]
\end{tikzcd}
\ = \ 
\begin{tikzcd}
	{T_2A} && A & \\
	&&& {T_1A} \\
	&& {} \\
	& {T_2A} && A
	\arrow["{a_2}", from=1-1, to=1-3]
	\arrow["1"', curve={height=18pt}, from=1-1, to=4-2]
	\arrow["{i_1}", from=1-3, to=2-4]
	\arrow["1"', curve={height=12pt}, from=1-3, to=4-4]
	\arrow["{\iota_1}"pos={0.25}, between={0}{0.45}, Rightarrow, nfold, from=2-4, to=3-3]
	\arrow["{a_1}", from=2-4, to=4-4]
	\arrow["{a_2}"', from=4-2, to=4-4]
\end{tikzcd}
\end{equation}
\begin{equation}\label{EQ_mixed_rewritinglaw_unit2}
\begin{tikzcd}
	{T_1A} && {} & \\
	& {T_{12}A} && {T_1A} \\
	A & {T_{21}A} \\
	& {T_2A} && A
	\arrow["{T_1i_2}"'{pos=0.7}, from=1-1, to=2-2]
	\arrow[out=5, in=135, "1", nfold, from=1-1, to=2-4]
	\arrow["{a_1}"', from=1-1, to=3-1]
	\arrow["{T_1\iota_2}"'{pos=0.6}, between={0.2}{1}, Rightarrow, nfold, from=1-3, to=2-2]
	\arrow["{T_1a_2}"', from=2-2, to=2-4]
	\arrow["\lambda", from=2-2, to=3-2]
	\arrow["\xi", between={0.2}{0.8}, Rightarrow, nfold, from=2-4, to=4-2]
	\arrow["{a_1}", from=2-4, to=4-4]
	\arrow["{i_2}"', from=3-1, to=4-2]
	\arrow["{T_2a_1}", from=3-2, to=4-2]
	\arrow["{a_2}"', from=4-2, to=4-4]
\end{tikzcd}
\quad=\quad
\begin{tikzcd}
	{T_1A} &&& \\
	&&& {T_1A} \\
	A &&{}&\\
	& {T_2A} && A
	\arrow[ out=5, in=135, "1", from=1-1, to=2-4]
	\arrow["{a_1}"', from=1-1, to=3-1]
	\arrow["{a_1}", from=2-4, to=4-4]
	\arrow["{i_2}"', from=3-1, to=4-2]
	\arrow[""{name=0, anchor=center, inner sep=0},  out=5, in=135, "1", from=3-1, to=4-4]
	\arrow["{a_2}"', from=4-2, to=4-4]
	\arrow["{\iota_2}", between={0.2}{1}, Rightarrow, nfold, from=3-3, to=4-2]
\end{tikzcd}
\end{equation}
\end{defi}
The morphisms of mixed distributive laws and their 2-cells are defined analogously to the lax--lax case.
As mentioned in Remark~\ref{lifty na ostatni kategorie algeber}, given a 2-distributive law $\lambda\colon T_{12}\Rightarrow T_{21}$, the 2-monad $T_2$ lifts also to the 2-category $\ColaxAlg{T_1}$ of colax $T_1$-algebras and their lax morphisms. We obtain the following version of Theorem~\ref{lax distr laws as lax algebras} for mixed distributive laws, whose proof is analogous to the proof of Theorem~\ref{lax distr laws as lax algebras}.

\begin{theo}\label{mixed distr laws as lax algebras} The 2-category of mixed distributive laws, morphisms between them, and their 2-cells is isomorphic to the 2-category $\LaxAlg{\widetilde{T}_2}$ of lax algebras for the 2-monad $\widetilde{T}_2$ acting on $\ColaxAlg{T_1}$. 
\end{theo}

\begin{pozn} The mixed distributive laws cannot be simply characterized in the 2-category $\hck$ of Construction~\ref{CON_paraconstr}, as was done in the lax--lax case. The reason is that we are mixing lax and colax algebras for two monads, which are themselves two lax structures.

Unlike in Theorem~\ref{velkej hajzl}, the composite map $a_2\circ T_2a_1\colon T_{21}A\to A$ in the mixed case has neither canonical lax nor colax $T_{21}$-algebra structure. However, the equalities \eqref{EQ_mixed_rewritinglaw_assoc1}--\eqref{EQ_mixed_rewritinglaw_unit2} are still meaningful, and we may think of the mixed distributive law as a \textit{bilax $\lambda$-algebra}.
\end{pozn}

\section{Examples of distributivity}\label{SEKCE_prikladv2}

In this section, we list common examples of categorical structures which admit a distributive law in the sense of Definitions~\ref{DEFI_rewriting_law} and~\ref{DEFI_mixed_rewriting_law}. These are: monads inside a 2-category (Example~\ref{Katka prijede az zitra odpoledne}), a lax $T$-algebra distributing over a monad, in particular monoidal monads (Example~\ref{PR_T1id_T2lib}), lax functors (Example~\ref{PR_laxfuns}), categories equipped with a zero object (Example~\ref{example:pointed}), commutativity of limits and colimits (Example~\ref{limits and colimits}), monoidal fibrations (Example~\ref{example:monoidal fibrations}), and bi-actegories (also called bimodule categories; Example~\ref{bimoduly}). Example~\ref{PR_abeliancats} recalls the characterization of abelian categories from the neighboring paper~\cite{MT2}. For completeness, we also mention the categorification of rings and their distributive law in Example~\ref{PR_rigcats}, although this goes beyond our framework since the 2-natural transformation $\lambda$ only satisfies the equalities \eqref{EQ_distrlawassoc1}, \eqref{EQ_distrlawassoc2} up to an invertible modification.

\begin{pr}[Distributivity of (co)monads]\label{Katka prijede az zitra odpoledne}
Let ${\id}_{\cat}$ denote the identity 2-monad on $\cat$, where both multiplication and unit are identity natural transformations. A lax ${\id}_{\cat}$-algebra is a category $\C$ together with a 1-monad $a\colon\C\to \C$ with multiplication $\gamma\colon a^2\Rightarrow a$ and unit $\iota\colon \id_\C \Rightarrow a$. The conditions \eqref{Dnes jsem objevil moc hezkou sushi restauraci}--\eqref{Priste si tam dam ramen.} of a lax algebra become precisely the monad conditions.  Similarly, a colax ${\id}_{\cat}$-algebra is a category $\C$ together with a 1-comonad $a\colon\C\to \C$.

Let $T_1=T_2=\id_{\cat}$ and $\lambda$ be the identity transformation. Consider a 2-cell $\xi$ as in~\eqref{2-cell xi} for two $\id_{\cat}$-algebras, which takes the form 
\[\begin{tikzcd}
	A & A \\
	A & A \ .
	\arrow["{a_2}", from=1-1, to=1-2]
	\arrow["{a_1}"', from=1-1, to=2-1]
	\arrow["\xi", between={0.2}{0.8}, Rightarrow, nfold, from=1-2, to=2-1]
	\arrow["{a_1}", from=1-2, to=2-2]
	\arrow["{a_2}"', from=2-1, to=2-2]
\end{tikzcd}\]
The distributive law $\xi$ of lax algebras recovers precisely the classical distributive law of 1-monads of \cite{distrlaws} described in Definition \ref{Katka_jeste_spi}. In particular, Theorem \ref{lax distr laws as lax algebras} yields a special case of Theorem \ref{PROP_composite_monad}.

Further, a mixed distributive law of a colax and a lax ${\id}_{\cat}$-algebra recovers precisely a distributive law \hbox{$\xi\colon st\Rightarrow ts$} of a comonad $s$ over a monad $t$ of~\cite[Def.~3]{BVS}. The distributive laws $ts\Rightarrow st$ studied in~\cite{PW1,PW2} are recovered in the same way by reversing the direction of $\xi$, which makes $(a_2,\xi)$ a colax morphism of colax ${\id}_{\cat}$-algebras; these are the lax algebras for the lift of $T_2$ to $\ColaxAlgc{T_1}$ from Remark~\ref{lifty na ostatni kategorie algeber}.
\end{pr}

\begin{pr}[Structure-preserving monads]\label{PR_T1id_T2lib}
Let $T_1$ be a 2-monad on $\ck$ and let $T_2 = {\id}_{\ck}$ be the identity
2-monad. The identity transformation $\lambda = 1_{T_1}$ is an invertible
2-distributive law. In this setting, the 2-category $\LaxAlg{\wT_2}$ equals the
2-category $\mathrm{Mnd}(\LaxAlg{T_1})$. Explicitly, an object of this
2-category consists of a lax $T_1$-algebra $(A,a_1, \gamma_1, \iota_1)$ and a
monad $(A, t, \mu, \eta)$, together with a 2-cell
\[\begin{tikzcd}
        {T_1A} & {T_1A} \\
        A & A\ ,
        \arrow["{T_1t}", from=1-1, to=1-2]
        \arrow["{a_1}"', from=1-1, to=2-1]
        \arrow["\xi", between={0.2}{0.8}, Rightarrow, nfold, from=1-2, to=2-1]
        \arrow["{a_1}", from=1-2, to=2-2]
        \arrow["t"', from=2-1, to=2-2]
\end{tikzcd}\]
such that $(t,\xi)$ is a lax $T_1$-morphism and $\mu$, $\eta$ are
algebra 2-cells; by Theorem~\ref{lax distr laws as lax algebras}, these
conditions are exactly the axioms~\eqref{EQ_rewriting}.
By Proposition~\ref{Za okny krasny podzim.}, the same data amount to a lax
$\widetilde{T}_1$-algebra, where $\widetilde{T}_1$ is the lift of $T_1$ to the
2-category $\mathrm{Mnd}_c(\ck)$ of monads in $\ck$ and \textit{colax} monad
morphisms. In fact, the assignment $\mathrm{Mnd}_c(-)$ is 2-functorial, and
$\wT_1$ equals $\mathrm{Mnd}_c(T_1)$.

\noindent A concrete example is provided by $T_1 = M$, the free strict monoidal category
2-monad, given by the formula \begin{equation}
 \label{monad for monoids}   
M(\C)=\sum_{n\geq 0}\C^{\x n}.\end{equation}
Recall that pseudo $M$-algebras correspond to (unbiased) monoidal categories,
see \cite[I.3]{higheroperads}. Then a distributive law $\xi$ of a monoidal
category $(A,\ox)$ over a monad $(A,t)$ is a family of maps
    \[\xi_{x_1\cdots x_n}\colon tx_1\ox\cdots\ox tx_n \longrightarrow
t(x_1\ox\cdots\ox x_n),\]
    compatible with the multiplication and unit of the monad, as well as with
the associator and unitors of the monoidal category. Proposition~\ref{Za okny
krasny podzim.} recovers the equivalence of two standard definitions: a
monoidal monad is a monad in the 2-category of monoidal categories and lax
monoidal functors (the original definition of \cite{Kock}), or equivalently a
monoid structure on a monad, see e.g.~\cite[Prop.~1.2.2]{Seal}.

\end{pr}

The following is an adaptation of a 2-monad whose lax algebras are lax functors (see e.g.~\cite[Example 2.4.27]{milothesis}). 

\begin{pr}[Lax functors]\label{PR_laxfuns}
Let $J_1, J_2$ be small 2-categories. We regard the set of objects $\ob J_i$ as a discrete 2-category and consider the 2-functor 2-category $[\ob J_1 \times \ob J_2, \cat]$. There is a 2-functor $T_1$ on it, sending a collection $W\colon \ob J_1 \times \ob J_2 \to \cat$ to the restriction of its left Kan extension along the inclusion
\[ \ob J_1 \times \ob J_2 \xhookrightarrow{} J _1 \times \ob J_2.\]
The value $T_1 W$ is given by the assignment:
\[ (j_1, j_2) \mapsto \sum_{x_1 \in \ob J_1} J_1(x_1,j_1) \times W(x_1, j_2).\]
and it can be checked that lax $T_1$-algebras are $(\ob J_2)$-indexed families of lax functors $J_1 \to \cat$. Doing the same with the other index, we obtain another 2-monad $T_2$ on $[\ob J_1 \times \ob J_2, \cat]$. The value $(T_2 \circ T_1)(W)$ is then given by the assignment:
\[ (j_1, j_2) \mapsto \sum_{x_1, x_2}J_2(x_2,j_2) \times J_1(x_1,j_1) \times W(x_1, x_2).\]
There is a canonical invertible 2-distributive law $\lambda\colon T_1 T_2 \Rightarrow T_2 T_1$ swapping $J_2(x_2,-)$ with $J_1(x_1,-)$ in the above description.

A collection $W$ that admits both a lax $T_1$- and $T_2$-algebra structure is equivalently a collection of lax functors~$(M_{x_1}, \gamma_{x_1}, \iota_{x_1})\colon J_2 \to \cat$ and $(L_{x_2}, \gamma_{x_2}, \iota_{x_2})\colon J_1 \to \cat$, for every $x_1 \in \ob J_1$ and $x_2 \in \ob J_2$, such that $$L_{x_2}(x_1) = M_{x_1}(x_2) = W(x_1,x_2).$$ 

\noindent A distributive law $\xi$  then amounts to
 natural transformations
\[ \xi_{u_1, u_2}\colon L_{j_2}(u_1) \circ M_{x_1}(u_2) \Longrightarrow M_{j_1}(u_2) \circ L_{x_2}(u_1)\]
for every pair of morphisms $(u_1, u_2)\colon (x_1, x_2) \to (j_1, j_2)$ in $J_1 \times J_2$.

This agrees with the notion of a distributive law between lax functors in the sense of \cite[Def.~3.1]{twodimbifunctorthm}. Moreover, Theorem \ref{velkej hajzl} implies the special case of \cite[Thm.~3.2]{twodimbifunctorthm} where~\hbox{$\cd = \cat$}. Mixed distributive law in this setting provides the notion of a distributivity between collections of lax and colax functors.

\end{pr}

\begin{pr}[Categories with zero object]\label{example:pointed}
  Let $\jed\colon \cat \to \cat$ be the constant 2-functor, whose value is the terminal category. It has an obvious 2-monad structure: the components of the unit $i$ are the terminal functors~$i_\C={!}_\C\colon \C\to \jed$ and the multiplication is $m_\C=\id_\jed$, the identity functor on $\jed$.
A lax $\jed$-algebra is a category~$\C$ together with a chosen terminal object $t$, as observed in \cite[Ex.~2.4.23]{milothesis}. Dually, a colax algebra is a category equipped with an initial object.

Let $T_1=T_2=\jed$ and $\lambda=\id$. For any colax $\jed$-algebra $(A,i)$ and lax $\jed$-algebra $(A,t)$ there is a unique mixed distributive law
\[\begin{tikzcd}
	\jed & \jed \\
	\jed & A \ .
	\arrow["{\id}", from=1-1, to=1-2]
	\arrow["{\id}"', from=1-1, to=2-1]
	\arrow["\xi", between={0.2}{0.8}, Rightarrow, nfold, from=1-2, to=2-1]
	\arrow["{i}", from=1-2, to=2-2]
	\arrow["{t}"', from=2-1, to=2-2]
\end{tikzcd}\]
coming from the unique morphism $\xi \colon i\to t$ from an initial object to the terminal. Thus, a category $\C$ admits a zero object if and only if it has a colax and a lax $\jed$-algebra structure for which the mixed distributive law $\xi$ is invertible.
  \end{pr}

\begin{pr}[Limits and colimits]\label{limits and colimits}
Every small category $J$ has a canonical comonoid structure given by the terminal map and the diagonal
    \[\jed \xleftarrow{!} J \xrightarrow{\Delta} J\x J.\]
    The comonoid induces a 2-monad $\Box^J\colon \C\mapsto \C^{J}$ on $\cat$, whose structure maps are given by precomposition with the comonoid structure maps $!$ and $\Delta$.
    A right adjoint $a\colon\C^J\to \C$ to the monad unit $!^*\colon \C\rightarrow\C^J$ induces an essentially unique lax $\Box^J$-algebra structure on~$a$ \cite[Lem.~2.4.16]{milothesis}, and the adjunction equips $\C$ with $J$-limits. Dually, a colax $\Box^J$-algebra, which is left adjoint to the monad unit, is equivalently a choice of $J$-colimits in~$\C$.

    For $T_i=\Box^{J_i}$, $i=1,2$, there is a 2-distributive law $\lambda$ induced by the symmetry isomorphism $$J_1\x J_2\cong J_2\x J_1.$$
Considering a colax $\Box^{J_1}$-algebra structure and a lax $\Box^{J_2}$-algebra structure on a common category $\C$, both coming from adjunctions, there is a unique mixed distributive law coming from the universal property of (co)limits, whose component on a diagram $D\in (\C^{J_2})^{J_1}$ is
\[\xi_D\colon \colim_{J_1}(\lim_{J_2}D_{j_1})\xrightarrow{\exists!} \lim_{J_2}(\colim_{J_1}(\lambda D)_{j_2}).\]
Commutativity of $J_2$-limits and $J_1$-colimits is thus expressed as invertibility of the 2-cell $\xi$. We have already observed a special case in Example~\ref{example:pointed} with $J_1=J_2=\emptyset$, the initial category.
\end{pr}
\begin{pr}[Monoidal fibrations]\label{example:monoidal fibrations}
 For a fixed category $\C$, the 2-monad $\cF$ for fibrations over $\C$ is described in great detail in~\cite[Ch.~9]{JY}. The monad consists of a 2-functor \[\cF\colon \cat/\C\to \cat/\C,\] which takes a functor $A\xrightarrow{p} \C$ to the projection $\cF(p)\xrightarrow{\pi_p} \C$, where $\cF(p)$ is a category of triples $(x,f,y)$ with~$x\in \C$, $y\in A$, and $f\colon x\to p(y)$ in $\C$.
   The morphisms \[(x',f',y')\to (x'',f'',y'')\] of $\cF(p)$ are pairs $(g,h)$ with $g\colon x'\to x''$ and $h\colon y'\to y''$, such that $p(h)f'=f''g$, and 
   the projection $\pi_p$ projects to the first component. A pseudoalgebra $(a,\gamma,\iota)$, with $a\colon \cF(p)\to A$ a functor over $\C$, assigns to each triple~$(x,f,y)$ an object
   \[f^*(y):=a(x,f,y)\]
   of $A$ over $x$. Applying $a$ to the morphism $(f,\id_y)\colon (x,f,y)\to (p(y),\id_{p(y)},y)$ and composing with the inverse of the unitor $\iota_y\colon y\to a(p(y),\id_{p(y)},y)$ gives the lift $\Tilde{f}\colon f^*(y)\to y$ of $f$ at $y$. Cartesianness of these lifts is ensured by
   the two-dimensional part of the pseudo $\cF$-algebra structure.

For a fixed strict monoidal category $(\C,\ox, I)$, the free monoidal 2-monad~$M$ of~\eqref{monad for monoids} extends to a 2-monad~$M_\C$ on $\cat/\C$ by 
\[M_{\C}(A\xrightarrow{p}\C)= MA\xrightarrow{Mp}M\C\xrightarrow{\ox}\C\]
and its pseudoalgebra is a monoidal category $A$ together with a strict monoidal functor~$p\colon A\to \C$.

Putting $T_1=M_\C$ and $T_2=\cF$, there is a natural 2-distributive law $\lambda\colon M_\C\cF \Rightarrow \cF M_\C$, which sends an $n$-tuple \[\big((x_1,f_1,y_1),\ldots , (x_n,f_n,y_n)\big) \in M_\C\cF (p\colon A\to \C)\] to the triple \[\big(x_1 \ox \cdots \ox x_n \ , \ f_1\ox\cdots\ox f_n \ ,\ (y_1,\ldots, y_n)\big)\in \cF M_\C (p\colon A\to \C).\] 

Let $p\colon(A,\boxtimes)\to(\C,\ox)$ be a pseudo $M_\C$-algebra, that is, a monoidal category $A$ with a strict monoidal functor $p$, and let $p$ also carry a pseudo $\cF$-algebra structure, that is, a cleavage $(x,f,y)\mapsto f^*(y)$ as above. A~distributive law between them has components
\[\xi\colon f_1^*(y_1)\boxtimes\cdots\boxtimes f_n^*(y_n)\longrightarrow(f_1\ox\cdots\ox f_n)^*(y_1\boxtimes\cdots\boxtimes y_n).\]
Such a $\xi$ exists and is unique: by~\eqref{EQ_rewritinglaw_unit2} and naturality, it is the canonical comparison map induced by the cartesian lift of $f_1\ox\cdots\ox f_n$. Hence $\xi$ is invertible if and only if $\boxtimes$ preserves cartesian arrows, that is, if and only if $p$ is a monoidal fibration in the sense of~\cite[Def.~12.1]{Shulman}, equivalently a pseudomonoid in the 2-category of fibrations~\cite[Prop.~3.2]{MV}; note that here the base $\C$ is strict and the fibration comes with a cleavage. Although all the involved structures are pseudo, which fits into the framework of~\cite{distlawspsmonads2}, to our knowledge this example has not been observed in that context.
\end{pr}
\begin{pr}[Bi-actegories]\label{bimoduly}
Let $(C,\ox,I)$ and $(D,\ox,I)$ be strict monoidal categories, and let $L_C,R_D\colon\cat\to\cat$ be the 2-functors
\[L_C(A)=C\x A,\qquad R_D(A)=A\x D,\]
with the 2-monad structures induced by the monoidal structures.
A lax $L_C$-algebra is a category $A$ with a \emph{lax left action} of $C$: a functor $\odot\colon C\x A\to A$ with natural maps
\[\gamma_1\colon c'\odot(c''\odot a)\to(c'\ox c'')\odot a,\qquad \iota_1\colon a\to I\odot a\]
in $A$ satisfying \eqref{Dnes jsem objevil moc hezkou sushi restauraci}--\eqref{Priste si tam dam ramen.}. Similarly, a lax $R_D$-algebra is a category $A$ with a \emph{lax right action} $\boxdot\colon A\x D\to A$ of~$D$, with natural maps
\[\gamma_2\colon(a\boxdot d')\boxdot d''\to a\boxdot(d'\ox d''),\qquad \iota_2\colon a\to a\boxdot I.\]

For $T_1=L_C$ and $T_2=R_D$, the re-bracketing isomorphisms $\lambda_A\colon C\x(A\x D)\to(C\x A)\x D$ form an invertible 2-distributive law $\lambda\colon L_CR_D\Rightarrow R_DL_C$.
A distributive law between a left action and a right action on~$A$ is a family of maps
\[\xi\colon c\odot(a\boxdot d)\to(c\odot a)\boxdot d,\]
natural in $c\in\ob C$, $a\in\ob A$, $d\in\ob D$, satisfying the equalities~\eqref{EQ_rewriting}.

When $\gamma_1,\iota_1,\gamma_2,\iota_2$ and $\xi$ are invertible, these are precisely the bi-actegories of~\cite[Def.~4.3.1]{CG}, with~$C$ and $D$ strict.
In the tensor-category literature, where all categories are moreover $k$-linear and abelian, the same structure is called a \textit{bimodule category}~\cite[Def.~2.10, Prop.~2.12]{bimod}.

The composite algebra 2-functor of Theorem~\ref{velkej hajzl} sends a bi-actegory to the action $(c,d)\cdot a=(c\odot a)\boxdot d$ of~$C\x D^{\mathrm{rev}}$ on~$A$; this is the functor in the equivalences of~\cite[Thm.~4.3.6]{CG} and~\cite[Prop.~2.12, Rem.~2.13]{bimod}.

Without invertibility, our setting gives notions of \emph{lax} and \emph{mixed bi-actegories}, which to our knowledge have not been considered before. In a lax bi-actegory, both actions are lax and $\xi$ need not be invertible (Definition~\ref{DEFI_rewriting_law}). In a mixed bi-actegory, the left action is colax and the right action is lax (Definition~\ref{DEFI_mixed_rewriting_law}).

For instance, let $B$ be a braided strict monoidal category (the product $\ox$ is strictly associative and unital) with braiding $\beta$. Left multiplication gives two strict actions of $B$ on itself, which we read as a left action of $B$ and a right action of $B^{\mathrm{rev}}$, the category $B$ with the reversed tensor product:
\[c\odot b=c\ox b,\qquad b\boxdot d=d\ox b.\]
 The braiding provides a distributive law
\[\xi_{c,b,d}=\beta_{c,d}\ox b\colon c\ox d\ox b\longrightarrow d\ox c\ox b.\]
Equalities~\eqref{EQ_rewriting} recover the two hexagon axioms of $\beta$ (in fact triangles, since $\ox$ is strict), and that $\beta_{I,d}$ and~$\beta_{c,I}$ are identities. Although both actions here are strict, their composite algebra is not; see Section~\ref{SEKCE_composite2monad}.
\end{pr}

\begin{pr}[Abelian categories]\label{PR_abeliancats}
    A monadic characterization of abelian categories of \cite{MT2} was the initial example of a distributive law between a colax and a lax algebra. An earlier work \cite[Thm.~8]{MT1} shows that, for a pointed category $\C$, the choice of kernels for each morphism of $\C$ is encoded as a normal lax algebra of a monad induced by the arrow functor ${\Box^\dva}$. The monad, however, operates on a certain 2-category of ${\Box^\dva}$-coalgebras which contains the category of pointed categories as a subcategory. The structure of the monad $\Box^\dva$ there is substantially different from the classical squaring monad of \cite{Tholen}.
    Dually, cokernels are normal colax algebras of a `complementary' monad structure on $\Box^\dva$. 
    
    There is a 2-distributive law $\lambda \colon \Box^{\dva\x\dva}\Rightarrow\Box^{\dva\x\dva}$ which flips a square along its main diagonal. The universal properties of kernels and cokernels induce a canonical mixed distributive law 
    \begin{equation}
    \begin{tikzcd}
	{\C^{\dva\x\dva}} && {\C^{\dva}} \\
	{\C^{\dva\x\dva}} \\
	{\C^{\dva}} && \C \ .
	\arrow[""{name=0, anchor=center, inner sep=0}, "{\ker^{\dva}}", from=1-1, to=1-3]
	\arrow["{\lambda}"', from=1-1, to=2-1]
	\arrow["{\coker}", from=1-3, to=3-3]
	\arrow["{\coker^{\dva}}"', from=2-1, to=3-1]
	\arrow[""{name=1, anchor=center, inner sep=0}, "{\ker}"', from=3-1, to=3-3]
	\arrow["\xi", between={0.2}{0.8}, Rightarrow, nfold, from=1-3, to=3-1]
\end{tikzcd}
\end{equation}
    
Abelian categories are characterized in \cite[Thm.~24]{MT2} as those additive categories with a colax and lax $\Box^\dva$-algebra structures, for which the components of $\xi$ are invertible at a certain class of squares.  
\end{pr}

\begin{pr}[Rig categories]\label{PR_rigcats}  
This example goes beyond our framework, since the corresponding 2-natural transformation $\lambda$ only satisfies the 2-distributive law equations up to an invertible modification (i.e.~it is a \textit{pseudo-distributive law} of \cite[Section 4]{distlawspsmonads}).

Let $T_1 := M$ be the free strict monoidal category 2-monad from Example~\ref{PR_T1id_T2lib} and let $T_2 := S$ be the free \emph{symmetric} strict monoidal category 2-monad. Recall that for a category $C$, $SC$ has the same objects as $MC$, but a morphism
\[ (\sigma, (f_1, \dots, f_n))\colon (a_1, \dots, a_n) \to (b_1, \dots, b_n),\]
consists of a tuple of a permutation $\sigma$ on $n$-element set, and $(f_i\colon a_{\sigma(i)} \to b_i)_{i=1}^n$ is a tuple of morphisms in $C$.

There is a canonical 2-natural transformation $\lambda\colon MS \Rightarrow SM$ that, when denoting the objects of $MC$ by $a_1 \dots a_n$ and the objects of $SC$ by $a_1 + \dots + a_n$, is generated by
\[\lambda\big((a+b)\cdot c\big)=(a\cdot c)+(b\cdot c),\]
\[\lambda\big(c\cdot(a+b)\big)=(c\cdot a)+(c\cdot b).\]

Given a category $C$ with an $M$-algebra structure $\otimes$ and an $S$-algebra structure $\oplus$, a distributive law $\xi$ is a family of morphisms generated by:
\[\xi_{ab,c}\colon (a\oplus b)\otimes c\longrightarrow (a\ox c)\oplus(b\ox c), \]
\[\xi_{c,ab}\colon c\ox (a\oplus b)\longrightarrow (c\ox a)\oplus(c\ox b).\]

This would yield an (unbiased) lax version of a \textit{rig category}.

\end{pr}

\appendix

\section{Proof of Theorem \ref{THM_lifting_of_T2}}\label{sekce_appendix}

In this proof, we write $m^j$ and $i^j$ for the multiplication and unit of $T_j$, and use subscripts for their components. The underlined parts indicate the next computation step. We proceed as follows:

\begin{itemize}
\item The tuple $(T_2A, T_2 a_1 \circ \lambda_A, T_2 \gamma_1 \lambda_{T_1 A} T_1 \lambda_A, T_2 \iota_1)$ is a lax $T_1$-algebra:
\begin{itemize}
\item The associativity law \eqref{Dnes jsem objevil moc hezkou sushi restauraci} follows from that of $\mbba_1$, on which $T_2(-)\lambda_{T_1^2A} T_1 \lambda_{T_1A} T_1^2 \lambda_A$ is applied:
\begin{equation}\label{EQ_appendixprof_1}
\begin{aligned}
T_2 \gamma_1 \lambda_{T_1 A} \underline{T_1 \lambda_A T_1 m^1_{T_2A}} \circ T_2 a_1 \lambda_A T_1(T_2 \gamma_1 \lambda_{T_1 A} T_1 \lambda_A) &\stackrel{\eqref{EQ_distrlawassoc1}}{=}\\
T_2 \gamma_1 \underline{\lambda_{T_1 A} T_1 T_2 m^1_A} T_1 \lambda_{T_1A} T_1^2 \lambda_A \circ T_2 a_1 \underline{\lambda_A T_1T_2 \gamma_1} T_1\lambda_{T_1 A} T_1^2 \lambda_A &=\\
T_2 \gamma_1 T_2 T_1 m^1_A \underline{\lambda_{T_1^2A} T_1 \lambda_{T_1A} T_1^2 \lambda_A} \circ T_2 a_1 T_2 T_1 \gamma_1 \underline{\lambda_{T_1^2A} T_1 \lambda_{T_1A} T_1^2 \lambda_A} &=\\
T_2(\underline{\gamma_1 T_1 m^1_A \circ a_1 T_1 \gamma_1})\lambda_{T_1^2 A}T_1 \lambda_{T_1A}T_1^2\lambda_A &\stackrel{\eqref{Dnes jsem objevil moc hezkou sushi restauraci}}{=}\\
T_2(\gamma_1 m^1_{T_1A} \circ \gamma_1 T_1^2 a_1)\lambda_{T_1^2 A}T_1 \lambda_{T_1A}T_1^2\lambda_A &=\\
T_2\gamma_1 \underline{T_2m^1_{T_1A} \lambda_{T_1^2 A}T_1 \lambda_{T_1A}}T_1^2\lambda_A \circ T_2 \gamma_1 \underline{T_2T_1^2 a_1 \lambda_{T_1^2 A}}T_1 \lambda_{T_1A}T_1^2\lambda_A &\stackrel{\eqref{EQ_distrlawassoc1}}{=}\\
T_2 \gamma_1 \lambda_{T_1A} \underline{m^1_{T_2 T_1A} T_1^2 \lambda_A} \circ T_2 \gamma_1 \lambda_{T_1 A} \underline{T_1 T_2 T_1 a_1 T_1 \lambda_{T_1A}} T_1^2 \lambda_A &=\\
T_2 \gamma_1 \lambda_{T_1A} T_1 \lambda_A m^1_{T_1 T_2 A} \circ T_2 \gamma_1 \lambda_{T_1 A} T_1 \lambda_A T_1^2 T_2 a_1 T_1^2 \lambda_A &=\\
T_2 \gamma_1 \lambda_{T_1A} T_1 \lambda_A m^1_{T_1T_2A} \circ T_2 \gamma_1 \lambda_{T_1 A} T_1 \lambda_A T_1^2(T_2 a_1 \lambda_A) &.
\end{aligned}
\end{equation}

\item The unit laws \eqref{Je to necely kilometr z kanclu.}, \eqref{Priste si tam dam ramen.} follow from those of $\mbba_1$, on which $T_2(-)\lambda_A$ is applied:
\begin{equation}\label{EQ_appendixprof_2}
\begin{aligned}
T_2 \gamma_1 \lambda_{T_1A} \underline{T_1 \lambda_A T_1 i^1_{T_2A}} \circ T_2 a_1 \underline{\lambda_A T_1 T_2 \iota_1} &\stackrel{\eqref{EQ_distrlawunit1}}{=}\\
T_2 \gamma_1 \underline{\lambda_{T_1A} T_1 T_2 i^1_A} \circ T_2 a_1 T_2 T_1 \iota_1 \lambda_A &=\\
T_2 \gamma_1 T_2 T_1 i^1_A \lambda_A \circ T_2 a_1 T_2 T_1 \iota_1 \lambda_A &=\\
T_2(\underline{\gamma_1 T_1 i^1_A \circ a_1 T_1 \iota_1})\lambda_A &\stackrel{\eqref{Je to necely kilometr z kanclu.}}{=} 1_{T_2a_1 \lambda_A}.\\
\\
T_2 \gamma_1 \lambda_{T_1A} \underline{T_1 \lambda_A i^1_{T_1 T_2 A}} \circ T_2 \iota_1 T_2 a_1 \lambda_A &=\\
T_2 \gamma_1 \underline{\lambda_{T_1A} i^1_{T_2 T_1 A}} \lambda_A \circ T_2 \iota_1 T_2 a_1 \lambda_A &\stackrel{\eqref{EQ_distrlawunit1}}{=}\\
T_2 \gamma_1 T_2 i^1_{T_1 A} \lambda_A \circ T_2 \iota_1 T_2 a_1 \lambda_A &=\\
T_2(\underline{\gamma_1 i^1_{T_1A} \circ \iota_1 a_1})\lambda_A &\stackrel{\eqref{Priste si tam dam ramen.}}{=} 1_{T_2 a_1 \circ \lambda_A}.
\end{aligned}
\end{equation}
\end{itemize}

\item The pair $(T_2f, T_2\phi\lambda_{A'})$ is a lax $T_1$-morphism: The morphism associativity and unit axioms \eqref{laxmor_assoc}, \eqref{laxmor_unit} follow from the axioms of $(f,\phi)$, on which $T_2(-)\lambda_{T_1A'}T_1\lambda_{A'}$ and $T_2(-)$ are applied, respectively:
\begin{equation}\label{EQ_appendixprof_3}
\begin{aligned}
T_2 f T_2 \gamma_1' \lambda_{T_1A'} T_1\lambda_{A'} \circ T_2\phi\lambda_{A'} T_1(T_2 a'_1 \lambda_{A'}) \circ T_2 a''_1 \lambda_{A''} T_1(T_2\phi\lambda_{A'}) &=\\
T_2 f T_2 \gamma_1' \lambda_{T_1A'} T_1\lambda_{A'} \circ T_2\phi\underline{\lambda_{A'} T_1 T_2 a'_1} T_1 \lambda_{A'} \circ T_2 a''_1 \underline{\lambda_{A''} T_1T_2\phi} T_1\lambda_{A'} &=\\
T_2 f T_2 \gamma_1' \lambda_{T_1A'} T_1\lambda_{A'} \circ T_2\phi T_2 T_1 a'_1 \lambda_{T_1A'} T_1 \lambda_{A'} \circ T_2 a''_1 T_2 T_1\phi\lambda_{T_1A'} T_1\lambda_{A'} &=\\
T_2(f\gamma_1' \circ \phi T_1 a'_1 \circ a''_1 T_1\phi)\lambda_{T_1A'} T_1\lambda_{A'} &\stackrel{\eqref{laxmor_assoc}}{=}\\
T_2(\phi m^1_{A'} \circ \gamma_1'' T_1^2 f)\lambda_{T_1A'} T_1\lambda_{A'} &=\\
T_2\phi\underline{T_2m^1_{A'}\lambda_{T_1A'} T_1\lambda_{A'}} \circ T_2\gamma_1'' \underline{T_2T_1^2 f\lambda_{T_1A'}} T_1\lambda_{A'} &\stackrel{\eqref{EQ_distrlawassoc1}}{=}\\
T_2\phi\lambda_{A'} m^1_{T_2A'} \circ T_2\gamma_1'' \lambda_{T_1A''} \underline{T_1T_2T_1f T_1\lambda_{A'}} &=\\
T_2\phi\lambda_{A'} m^1_{T_2A'} \circ T_2\gamma_1'' \lambda_{T_1A''} T_1\lambda_{A''} T_1^2 T_2f &.\\
\\
T_2\phi\underline{\lambda_{A'} i^1_{T_2A'}} \circ T_2\iota_1'' T_2f &\stackrel{\eqref{EQ_distrlawunit1}}{=}\\
T_2\phi T_2i^1_{A'} \circ T_2\iota_1'' T_2f &=\\
T_2(\underline{\phi i^1_{A'} \circ \iota_1'' f}) &\stackrel{\eqref{laxmor_unit}}{=} T_2f T_2\iota_1'.
\end{aligned}
\end{equation}

\item The 2-cell $T_2\alpha$ is $T_1$-algebra 2-cell: The equation \eqref{alg_2cell} follows from the 2-cell axiom for $\alpha$, on which $T_2(-)\lambda_{A'}$ is applied:
\begin{equation*}
\begin{aligned}
T_2\psi\lambda_{A'} \circ T_2a_1'' \underline{\lambda_{A''} T_1T_2\alpha} &=\\
T_2\psi\lambda_{A'} \circ T_2a_1'' T_2T_1\alpha\lambda_{A'} &=\\
T_2(\underline{\psi \circ a_1'' T_1\alpha})\lambda_{A'} &=\\
T_2(\alpha a_1' \circ \phi)\lambda_{A'} &=\\
T_2\alpha T_2a_1'\lambda_{A'} \circ T_2\phi\lambda_{A'} &.
\end{aligned}
\end{equation*}

\item For the rest of the proof, let us unpack $\wT_2^2\mbba_1$. It equals the following tuple:
\[ (T_2^2A,\ T_2^2 a_1\circ T_2\lambda_A\circ\lambda_{T_2A},
T^2_2\gamma_1 T_2\lambda_{T_1A} T_2T_1\lambda_A\lambda_{T_1T_2A}T_1\lambda_{T_2A},
T_2^2\iota_1). \]
In order to see that $m^2_A$ is a strict $T_1$-morphism $\wT_2^2 \mbba_1 \to \wT_2 \mbba_1$ and that $i^2_A$ is a strict morphism $\mbba_1 \to \wT_2 \mbba_1$, observe first that the accompanying 2-cells for both are the identities:
\begin{equation}\label{EQ_aneta_langerova}
    \begin{tikzcd}
	&&&& {T_{122}A} && {T_{12}A} \\
	{T_1A} && {T_{12}A} && {T_{212}A} && {T_{21}A} \\
	&& {T_{21}A} && {T_{221}A} \\
	A && {T_2A} && {T_{22}A} && {T_2A}
	\arrow[""{name=0, anchor=center, inner sep=0}, "{T_1m^2}", from=1-5, to=1-7]
	\arrow["{\lambda T_2}"', from=1-5, to=2-5]
	\arrow["\lambda", from=1-7, to=2-7]
	\arrow[""{name=1, anchor=center, inner sep=0}, "{T_1i^2}", from=2-1, to=2-3]
	\arrow[""{name=2, anchor=center, inner sep=0}, "{i^2T_1}"', from=2-1, to=3-3]
	\arrow["{a_1}"', from=2-1, to=4-1]
	\arrow["\lambda", from=2-3, to=3-3]
	\arrow["{T_2 \lambda}"', from=2-5, to=3-5]
	\arrow["{T_2a_1}", from=2-7, to=4-7]
	\arrow["{T_2a_1}", from=3-3, to=4-3]
	\arrow[""{name=3, anchor=center, inner sep=0}, "{m^2 T_1}", from=3-5, to=2-7]
	\arrow["{T_{22}a_1}"', from=3-5, to=4-5]
	\arrow["{i^2}"', from=4-1, to=4-3]
	\arrow["{m^2}"', from=4-5, to=4-7]
	\arrow["{\eqref{EQ_distrlawassoc2}}"{description}, draw=none, from=0, to=3]
	\arrow["{\eqref{EQ_distrlawunit2}}", draw=none, from=1, to=2]
\end{tikzcd}
\end{equation}
For lax morphisms $(f,\phi)\colon \mbba' \to \mbba''$ whose 2-cell $\phi$ is the identity, the associativity and unit axioms amount to the following:
\[ f\gamma' = \gamma'' T^2 f \qquad \iota''f = f \iota'.\]

The morphism unit axioms follow directly from the 2-naturalities of $i^2, m^2$. The morphism associativity axioms amount to the following verifications:
\begin{equation*}
\begin{aligned}
i^2_A\gamma_1 &= T_2\gamma_1 \underline{i^2_{T_1^2A}}\\
&\stackrel{\eqref{EQ_distrlawunit2}}{=} T_2\gamma_1\lambda_{T_1A} \underline{T_1i^2_{T_1A}}\\
&\stackrel{\eqref{EQ_distrlawunit2}}{=} T_2\gamma_1\lambda_{T_1A} T_1\lambda_A T_1^2i^2_A.
\end{aligned}
\end{equation*}
\begin{equation*}
\begin{aligned}
\underline{m^2_A T_2^2\gamma_1}T_2\lambda_{T_1A}T_2T_1\lambda_A\lambda_{T_1T_2A}T_1\lambda_{T_2A} &=\\
T_2\gamma_1 m^2_{T_1^2A}T_2\lambda_{T_1A}\underline{T_2T_1\lambda_A\lambda_{T_1T_2A}}T_1\lambda_{T_2A} &=\\
T_2\gamma_1\underline{m^2_{T_1^2A}T_2\lambda_{T_1A}\lambda_{T_2T_1A}}T_1T_2\lambda_A T_1\lambda_{T_2A} &\stackrel{\eqref{EQ_distrlawassoc2}}{=}\\
T_2\gamma_1\lambda_{T_1A}T_1(\underline{m^2_{T_1A}T_2\lambda_A\lambda_{T_2A}}) &\stackrel{\eqref{EQ_distrlawassoc2}}{=}\\
T_2\gamma_1\lambda_{T_1A}T_1\lambda_A T_1^2m^2_A &.
\end{aligned}
\end{equation*}

\item What remains to prove is the 2-naturality of $\widetilde{m}^2\colon \wT_2^2 \Rightarrow \wT_2$ and $\widetilde{i}^2\colon 1 \Rightarrow \wT_2$. Given a 1-cell $(f,\phi)\colon \mbba_1'\to\mbba_1''$ in $\LaxAlg{T_1}$, the underlying 1-cells in the naturality squares are equal because of the naturality of $m^2\colon T_2^2 \Rightarrow T_2$ and $i^2\colon 1 \Rightarrow T_2$. For the accompanying 2-cells, this amounts to the following verification:
\begin{equation*}
T_2\phi\lambda_{A'}T_1i^2_{A'} = T_2\phi i^2_{T_1A'} = i^2_{A''}\phi,
\end{equation*}
\begin{equation*}
\begin{aligned}
m^2_{A''}T_2(T_2\phi\lambda_{A'})\lambda_{T_2A'} &=\\
\underline{m^2_{A''}T_2^2\phi}T_2\lambda_{A'}\lambda_{T_2A'} &=\\
T_2\phi\underline{m^2_{T_1A'}T_2\lambda_{A'}\lambda_{T_2A'}} &=\\
T_2\phi\lambda_{A'}T_1m^2_{A'} &.
\end{aligned}
\end{equation*}
The 2-naturality follows from that of $m^2$ and $i^2$, since the forgetful 2-functor $\LaxAlg{T_1}\to\ck$ is injective on 2-cells.

\end{itemize}
\section{Proof of Proposition \ref{Za okny krasny podzim.}}\label{odporny_pocasi_venku}

In this proof, we write $m^j$ and $i^j$ for the multiplication and unit of $T_j$, and use subscripts for their components.

The first part follows from the fact that if $(f,\phi)$ is a lax morphism of monads in a 2-category in which $\phi$ is invertible, $(f,\phi^{-1})$ is a colax morphism. Apply this statement to $(T_2, \lambda)$, and its dual to $(T_1,\lambda)$ in Definition~\ref{Katka_jeste_spi}.

Let us now prove the second part, and we start with objects. An object of $\LaxAlg{\widetilde{T}_1}$ consists of a lax $T_2$-algebra $\mbba_2$, a colax $T_2$-morphism $(a_1, \xi \lambda^{-1}_A)\colon \widetilde{T}_1\mbba_2 \to \mbba_2$, and algebra 2-cells $\gamma_1, \iota_1$ between colax $T_2$-morphisms:

\[\begin{tikzcd}[labels={font=\footnotesize}]
	{\wT_1^2\mbba_2} & {} & {\wT_1\mbba_2} \\
	{\wT_1\mbba_2} & {} & {\mbba_2}
	\arrow["{\wT_1(a_1, \xi \lambda_A^{-1})}", from=1-1, to=1-3]
	\arrow["{\widetilde{m}^1_{\mbba_2}}"', from=1-1, to=2-1]
	\arrow["{\gamma_1}", between={0.2}{0.8}, Rightarrow, nfold, from=1-2, to=2-2]
	\arrow["{(a_1, \xi \lambda_A^{-1})}", from=1-3, to=2-3]
	\arrow["{(a_1, \xi \lambda_A^{-1})}"', from=2-1, to=2-3]
\end{tikzcd}
\qquad
\begin{tikzcd}[labels={font=\footnotesize}]
{\mbba_2} & \\
	{\wT_1\mbba_2} & {\mbba_2}
	\arrow["{\widetilde{i}^1_{\mbba_2}}"', from=1-1, to=2-1]
	\arrow[""{name=0, anchor=center, inner sep=0}, "1", from=1-1, to=2-2]
	\arrow["{(a_1, \xi\lambda^{-1}_A)}"', from=2-1, to=2-2]
	\arrow["{\iota_1}"', between={0.2}{0.9}, Rightarrow, nfold, from=0, to=2-1]
\end{tikzcd}\]

The colax $T_2$-morphism equalities for $(a_1, \xi \lambda_A^{-1})\colon \widetilde{T}_1\mbba_2 \to \mbba_2$ (dual to \eqref{laxmor_assoc}, \eqref{laxmor_unit}) amount to the first two equalities mentioned below, while the fact that $\gamma_1$ and $\iota_1$ are $T_2$-algebra 2-cells amounts to the latter two equalities:
\begin{align}
\xi\lambda_A^{-1}m^2_{T_1A} \circ a_1T_1\gamma_2(\lambda_{T_2A}^{-1}T_2\lambda_A^{-1}) &= \gamma_2T_2^2a_1 \circ a_2T_2(\xi\lambda_A^{-1}) \circ (\xi\lambda_A^{-1})T_2(T_1a_2\lambda_A^{-1}),\label{EQ_lambdainv_xi_assoc2}\\
\xi\lambda_A^{-1}i^2_{T_1A} \circ a_1T_1\iota_2 &= \iota_2a_1,\label{EQ_lambdainv_xi_unit2}\\
\xi \lambda^{-1}_A T_2 m^1_A \circ \gamma_1 T_{11}a_2 T_1 \lambda^{-1}_A \lambda^{-1}_{T_1A} &= a_2 T_2 \gamma_1 \circ \xi \lambda^{-1}_A T_{21}a_1 \circ a_1 T_1 \xi T_1 \lambda^{-1}_A \lambda^{-1}_{T_1A},\label{EQ_lambdainv_xi_assoc1}\\
\xi \lambda^{-1}_A T_2i^1_A \circ \iota_1 a_2 &= a_2 T_2 \iota_1.\label{EQ_lambdainv_xi_unit1}
\end{align}
Using equations $T_1 i^2 = \lambda^{-1} i^2 T_1$ and $\lambda^{-1} T_2 i^1 = i^1 T_2$ derived from \eqref{EQ_distrlawunit1}, \eqref{EQ_distrlawunit2}, observe that \eqref{EQ_lambdainv_xi_unit2}, \eqref{EQ_lambdainv_xi_unit1} correspond precisely to the unit laws \eqref{EQ_rewritinglaw_unit2}, \eqref{EQ_rewritinglaw_unit1} in the definition of a distributive law $\xi$.

Next, using equations $T_1m^2 \circ (T_2 \lambda_A \circ \lambda_{T_2A})^{-1} = \lambda^{-1}_A \circ m^2 T_1$ and $\lambda^{-1} \circ T_2 m^1 = m^1 T_2 \circ (\lambda T_1 \circ T_1\lambda)^{-1}$ derived from \eqref{EQ_distrlawassoc2}, \eqref{EQ_distrlawassoc1}, observe that:
\begin{itemize}
    \item \eqref{EQ_lambdainv_xi_assoc2} corresponds precisely  to \eqref{EQ_rewritinglaw_assoc2} pre-whiskered with $(T_2 \lambda \circ \lambda T_2)^{-1}$, and
    \item \eqref{EQ_lambdainv_xi_assoc1} corresponds precisely to \eqref{EQ_rewritinglaw_assoc1} pre-whiskered with $(\lambda T_1 \circ T_1 \lambda)^{-1}$.
\end{itemize}

\noindent Next, let us compare morphisms in the two 2-categories. In $\LaxAlg{\wT_1}$, a morphism $(\mbba_2', \xi' \lambda^{-1}_{A'}, \mbba_1') \to (\mbba_2'', \xi'' \lambda^{-1}_{A''}, \mbba_1'')$ consists of a colax $T_2$-morphism $(f, \phi_2)\colon \mbba_2' \to \mbba_2''$ and a $T_2$-algebra 2-cell as below left:
\[
\begin{tikzcd}
	{\wT_1 \mbba'_2} && {\wT_1 \mbba''_2} \\
	{\mbba'_2} && {\mbba''_2}
	\arrow[""{name=0, anchor=center, inner sep=0}, "{\wT_1 (f,\phi_2)}", from=1-1, to=1-3]
	\arrow["{(a_1',\xi'\lambda^{-1}_{A'})}"', from=1-1, to=2-1]
	\arrow["{(a_1'',\xi''\lambda^{-1}_{A''})}", from=1-3, to=2-3]
	\arrow[""{name=1, anchor=center, inner sep=0}, "{(f,\phi_2)}"', from=2-1, to=2-3]
	\arrow["{\phi_1}", between={0.2}{0.8}, Rightarrow, nfold, from=0, to=1]
\end{tikzcd}
\qquad
\begin{tikzcd}
	{\wT_2 \mbba'_1} && {\wT_2 \mbba''_1} \\
	{\mbba'_1} && {\mbba''_1}
	\arrow[""{name=0, anchor=center, inner sep=0}, "{\wT_2 (f,\phi_1)}", from=1-1, to=1-3]
	\arrow["{(a_2',\xi')}"', from=1-1, to=2-1]
	\arrow["{(a_2'',\xi'')}", from=1-3, to=2-3]
	\arrow[""{name=1, anchor=center, inner sep=0}, "{(f,\phi_1)}"', from=2-1, to=2-3]
	\arrow["{\phi_2}"', between={0.2}{0.8}, Rightarrow, nfold, from=1, to=0]
\end{tikzcd}\]
subject to axioms that make $(f,\phi_1)$ a lax $T_1$-morphism. Also, the $T_2$-algebra 2-cell axiom for $\phi_1$ is the following:
\begin{equation}\label{EQ_hahahah}
    \phi_2 T_2 a'_1 \circ f \xi' \lambda^{-1} \circ \phi_1 T_1 a_2' \lambda^{-1} = a''_2 T_2 \phi_1 \circ \xi'' \lambda^{-1} T_{21}f \circ a''_1 T_1 \phi_2 \lambda^{-1}
\end{equation}

In $\LaxAlgc{\wT_2}$, a morphism $(\mbba_1', \xi', \mbba_2') \to (\mbba_1'', \xi'', \mbba_2'')$ consists of a lax $T_1$-morphism $(f,\phi_1)\colon \mbba_1' \to \mbba_1''$ and a $T_1$-algebra 2-cell as above right, subject to axioms that make $(f,\phi_2)$ a colax $T_2$-morphism. Observe that in this case, the $T_1$-algebra 2-cell axiom for $\phi_2$ is precisely \eqref{EQ_hahahah} pre-whiskered with $\lambda_{A'}$, so at the level of 1-cells, we are done.

Since a 2-cell in both $\LaxAlgc{\wT_2}$ and $\LaxAlg{\wT_1}$ is a 2-cell in $\ck$ that is both a $T_1$-algebra and $T_2$-algebra 2-cell, we are done.

\bigskip
\noindent\textsc{Miloslav {\v S}t{\v e}p{\' a}n}, Institute of Mathematical Methods in Medicine and Data Based Modeling, Johannes Kepler University Linz,
Altenbergerstrasse 69,
A-4040 Linz, Austria\\
\textit{Email address:} \texttt{miloslav.stepan@jku.at}

\medskip
\noindent\textsc{Dominik Trnka}, Institute of Mathematics, The Czech
  Academy of Sciences, {\v Z}itn{\'a} 25, 115 67 Praha, The Czech Republic\\
\textit{Email address:} \texttt{trnka@math.cas.cz}
\end{document}